\documentclass[12pt,a4paper]{article}
\usepackage{amsmath, amssymb, amsthm, amsfonts}
\usepackage{geometry}
\newtheorem{theorem}{Theorem}[section]
\newtheorem{lemma}[theorem]{Lemma}
\newtheorem{proposition}[theorem]{Proposition}
\newtheorem{corollary}[theorem]{Corollary}
\theoremstyle{definition}
\newtheorem{definition}[theorem]{Definition}
\newtheorem{example}[theorem]{Example}
\newtheorem{remark}[theorem]{Remark}

\begin{document}

\title{Power Series Methods with Real Exponents for Double Sequences}

\author{
    Sevda Y{\i}ld{\i}z\thanks{Department of Mathematics, Faculty of Arts and Sciences, Sinop University, Sinop, T\"{u}rkiye. E-mail: sevdaorhan@sinop.edu.tr}
}

\date{}
\maketitle

\begin{abstract}
We study a power series method $P_{p,q,r}^2$ for double sequences, determined by nonnegative weights $p=(p_{mn})$ and strictly increasing sequences $(q_m)$, $(r_n)$ of nonnegative real exponents, together with the induced density and statistical convergence. We characterize the regularity of $P_{p,q,r}^2$ for every radius of convergence $R^*\in(0,\infty]$ and show that, for $R^*=\infty$, the direct analogues of the classical regularity conditions are necessary but not sufficient, even for strictly positive weights. Since a double sequence is statistically convergent to $L$ with respect to some regular method $P_{p,q,r}^2$ if and only if this holds for some regular classical double power series method, we compare methods with the same weights. For $R^*=1$, replacing the exponents by bounded perturbations or positive multiples preserves densities as well as summability and limits of bounded double sequences; $P_{p,q,r}^2$ includes the weighted mean method $(\bar{N},p)$ for bounded double sequences and, under a doubling condition, has the same sets of density zero as $(\bar{N},p)$. If this condition fails, $P_{p,q,r}^2$-statistical convergence can be strictly stronger than statistical convergence with respect to the double natural density and the double Abel method, with $p_{mn}\equiv1$ in all three methods. We also prove a Vitali-type characterization of strong convergence and a Korovkin-type theorem with quantitative estimates in terms of the modulus of continuity. For suitable exponents and $p_{mn}\equiv1$, we give positive linear operators, based on bivariate Kantorovich operators, whose approximation error is $P_{p,q,r}^2$-statistically convergent to zero for every continuous $f$ but, for $f\equiv1$, not with respect to the double natural density or the double Abel method.
\end{abstract}

\noindent\textbf{Keywords:} Double sequences; Power series methods; Statistical convergence; Inclusion theorems; Korovkin-type approximation; Modulus of continuity.

\noindent\textbf{2020 Mathematics Subject Classification:} Primary 40G10; Secondary 40A35, 40B05, 40D25, 41A36.

\section{Introduction}

A real double sequence $x = (x_{mn})_{m,n\in\mathbb{N}_0}$, where $\mathbb{N}_0 := \{0,1,2,\dots\}$, converges to $L\in\mathbb{R}$ in Pringsheim's sense \cite{P}, written $P\text{-}\lim_{m,n} x_{mn} = L$, if for every $\varepsilon > 0$ there exists $N \in \mathbb{N}_0$ such that $|x_{mn} - L| < \varepsilon$ whenever $m,n > N$. To assign limits to double sequences that do not converge in Pringsheim's sense, summability theory uses, besides matrix methods, non-matrix methods such as power series methods. Let $p = (p_{mn})$ be a double sequence of nonnegative real numbers with $p_{00} > 0$ such that
\begin{equation*}
    p(a,b) := \sum_{m,n=0}^{\infty} p_{mn} a^m b^n
\end{equation*}
converges for $a,b \in (0, R)$, where $R \in (0, \infty]$. A double sequence $x = (x_{mn})$ is summable to $L$ by the classical double power series method $P_p^2$ if the series $\sum_{m,n=0}^{\infty} p_{mn} x_{mn} a^m b^n$ converges for all $a,b\in(0,R)$ and
\begin{equation*}
    \lim_{a,b \to R^-} \frac{1}{p(a,b)} \sum_{m,n=0}^{\infty} p_{mn} x_{mn} a^m b^n = L;
\end{equation*}
here and throughout, limits in two variables are taken in Pringsheim's sense. For $R=1$, Baron and Tietz \cite{BaronTietz1994} noted that $P_p^2$ preserves the Pringsheim limit of every bounded Pringsheim-convergent double sequence if and only if
\begin{equation}\label{eq:bs_reg}
    \lim_{a,b \to 1^-} \frac{1}{p(a,b)} \sum_{m=0}^{\infty} p_{m\upsilon} a^m = 0 \quad \text{and} \quad \lim_{a,b \to 1^-} \frac{1}{p(a,b)} \sum_{n=0}^{\infty} p_{\mu n} b^n = 0
\end{equation}
for each fixed $\mu, \upsilon \in \mathbb{N}_0$ (see also \cite{baron}). This criterion has also been stated for arbitrary $R\in(0,\infty]$ (see \cite{Dirik2019} and \cite{SahinOkcu2018}). For $R = \infty$, however, the conditions \eqref{eq:bs_reg}, with $1^-$ replaced by $R^-$, are necessary but no longer sufficient for regularity, as Remark~\ref{rem:regularity_hypotheses}(i) shows.

Statistical convergence was introduced by Fast \cite{F} and Steinhaus \cite{S} and extended to double sequences by M\'{o}ricz \cite{M} and by Mursaleen and Edely \cite{Mursaleen}. For $K \subseteq \mathbb{N}_0^2$, the double natural density is defined by
\begin{equation*}
    \delta_2(K) := P\text{-}\lim_{u,v \to \infty} \frac{|\{(m,n) \in K : m \le u,\; n \le v\}|}{(u+1)(v+1)},
\end{equation*}
whenever the Pringsheim limit exists. \"{U}nver and Orhan \cite{Unver2019} (see also \cite{Unver2015}) introduced $P_p$-statistical convergence, characterized strong $P_p$-convergence in terms of $P_p$-statistical convergence and $P_p$-uniform integrability, and proved a $P_p$-statistical analogue of the Korovkin-type theorem of Gadjiev and Orhan \cite{Gadjiev2002}; for further results on uniform integrability via power series methods, see \cite{OrdCabrera2022, UnverBayram2022}. For double sequences, $P_p^2$-statistical convergence and the associated uniform integrability were studied in \cite{Yildiz2024}, and Korovkin-type theorems via power series methods, including statistical and modular versions, were obtained in \cite{Dirik2019, SahinOkcu2018, Yildiz2023}; see also \cite{Dirik2010} for double statistical convergence. Further approximation results via power series methods can be found in \cite{Demirci2022, Demirci2025}, and rates of convergence in related summability settings in \cite{Atlihan2022, Soylemez2017, Soylemez2021, Srivastava2020}.

Kwee \cite{Kwee} extended classical power series methods to the $(J,p_n,q_n)$ method for single sequences, in which the integer exponents are replaced by a strictly increasing sequence $(q_n)$ of nonnegative real numbers tending to infinity, and proved that this method includes the weighted mean method $(\bar{N},p_n)$. Chi \cite{Chi} placed this construction in the setting of families of numbers indexed by an arbitrary set $I$, with an exponent map $\varphi\colon I\to[0,\infty)$, and introduced the associated statistical and strong convergence. For $I=\mathbb{N}_0^2$, the kernel in Chi's framework has the form $t^{\varphi(m,n)}$ with a single parameter $t$, whereas in the method considered here the factors $a^{q_m}$ and $b^{r_n}$ depend on two independent parameters. For single sequences and strictly increasing integer exponents $(q_t)$, Dirik and Belen \cite{DirikBelen2026} proved a Vitali-type characterization, a Korovkin-type theorem, and rates of convergence for the associated statistical convergence; they also asked which conditions on $(q_t)$ make $P$-statistical and $P^{q_t}$-statistical convergence equivalent.

The present paper studies a two-parameter power series method $P_{p,q,r}^2$ for double sequences, with real exponents $(q_m)$ and $(r_n)$. Theorem~\ref{thm:regularity} extends the regularity criterion to every $R^*\in(0,\infty]$, and Remark~\ref{rem:regularity_hypotheses}(i) shows that, in contrast to the case $R^*<\infty$, the factors $a^{q_\mu}$ and $b^{r_\upsilon}$ in the regularity conditions cannot be omitted when $R^*=\infty$. Since a double sequence is statistically convergent to $L$ with respect to some regular $P_{p,q,r}^2$ method if and only if this holds for some regular classical double power series method (Proposition~\ref{prop:union_equivalence}), we study the effect of the exponents for a fixed weight sequence $p$. For $R^*=1$, we show in Section~\ref{sec:comparison} that bounded perturbations and positive multiples of the exponents leave the densities and the summability of bounded double sequences, together with the limits, unchanged; that $P_{p,q,r}^2$ includes $(\bar{N},p)$ for bounded double sequences, without any regularity assumption; and that the two methods have the same sets of density zero under a doubling condition. With unit weights, we construct an example showing that this inclusion can be strict: the characteristic sequence of a suitable set is $P_{p,q,r}^2$-summable and $P_{p,q,r}^2$-statistically convergent to $0$, but it is summable neither by the Ces\`{a}ro method $(C,1,1)$ nor by the double Abel method, and it is not statistically convergent with respect to the double natural density or the double Abel method. Section~\ref{sec:statistical} collects basic properties of the $P_{p,q,r}^2$-density and the corresponding statistical convergence, which are bivariate analogues of known facts for regular nonnegative summability methods. Sections~\ref{sec:korovkin} and~\ref{sec:rates} contain a Korovkin-type theorem and rates of convergence; their main purpose is to transfer the separation obtained in Section~\ref{sec:comparison} to positive linear operators (Example~\ref{ex:kantorovich}).

\section{The Method $P_{p,q,r}^2$ and Its Regularity}\label{sec:regularity}

Motivated by Kwee's construction, let $p = (p_{mn})_{m,n\in\mathbb{N}_0}$ be a double sequence of nonnegative real numbers with $p_{00} > 0$, and let $(q_m)_{m\in\mathbb{N}_0}$ and $(r_n)_{n\in\mathbb{N}_0}$ be strictly increasing sequences of nonnegative real numbers such that $q_m \to \infty$ and $r_n \to \infty$. Consider the series
\begin{equation}\label{eq:generator}
    p^*(a,b) := \sum_{m,n=0}^{\infty} p_{mn} a^{q_m} b^{r_n},
\end{equation}
and let
\begin{equation*}
    R^* := \sup\big\{R>0 : p^*(a,b)<\infty \text{ for all } a,b\in(0,R)\big\}
\end{equation*}
denote its convergence radius. We assume that the set on the right-hand side is nonempty, so that $R^*\in(0,\infty]$ and $p^*(a,b)<\infty$ for all $a,b\in(0,R^*)$. Since $p_{00} > 0$, we have $p^*(a,b) \ge p_{00} a^{q_0} b^{r_0} > 0$ for all $a,b \in (0, R^*)$.

\begin{definition}\label{def:summability}
A real double sequence $x = (x_{mn})$ is said to be $P_{p,q,r}^2$-summable to $L \in \mathbb{R}$ (written $P_{p,q,r}^2\text{-}\lim x_{mn} = L$) if the series $\sum_{m,n=0}^{\infty} p_{mn} x_{mn} a^{q_m} b^{r_n}$ converges for all $a,b \in (0, R^*)$ and
\begin{equation*}
    \lim_{a,b \to (R^*)^-} \frac{1}{p^*(a,b)} \sum_{m,n=0}^{\infty} p_{mn} x_{mn} a^{q_m} b^{r_n} = L,
\end{equation*}
that is, for every $\varepsilon > 0$ there exists $a_0 \in (0, R^*)$ such that the ratio lies within $\varepsilon$ of $L$ whenever $a_0 \le a,b < R^*$.
\end{definition}

We say that $P_{p,q,r}^2$ is \emph{regular} if every bounded double sequence $x$ with $P\text{-}\lim_{m,n}x_{mn}=L$ is $P_{p,q,r}^2$-summable to $L$.

\begin{theorem}\label{thm:regularity}
Let $p = (p_{mn})$, $(q_m)$, $(r_n)$, and $R^* \in (0, \infty]$ be as above. Then $P_{p,q,r}^2$ is regular if and only if
\begin{equation}\label{eq:reg_cond}
    \lim_{a,b \to (R^*)^-} \frac{b^{r_\upsilon}}{p^*(a,b)} \sum_{m=0}^{\infty} p_{m\upsilon} a^{q_m} = 0
    \quad \text{and} \quad
    \lim_{a,b \to (R^*)^-} \frac{a^{q_\mu}}{p^*(a,b)} \sum_{n=0}^{\infty} p_{\mu n} b^{r_n} = 0
\end{equation}
for every fixed $\mu, \upsilon \in \mathbb{N}_0$.
\end{theorem}

\begin{proof}
(\emph{Necessity.}) Assume that $P_{p,q,r}^2$ is regular. For a fixed $\mu \in \mathbb{N}_0$, define $x^{(\mu)} = (x^{(\mu)}_{mn})$ by $x^{(\mu)}_{mn} = 1$ if $m = \mu$ and $x^{(\mu)}_{mn} = 0$ otherwise. Then $x^{(\mu)}$ is bounded and $P\text{-}\lim_{m,n} x^{(\mu)}_{mn} = 0$, so regularity yields
\begin{equation*}
    \lim_{a,b \to (R^*)^-} \frac{1}{p^*(a,b)} \sum_{m,n=0}^{\infty} p_{mn} x^{(\mu)}_{mn} a^{q_m} b^{r_n}
    = \lim_{a,b \to (R^*)^-} \frac{a^{q_\mu}}{p^*(a,b)} \sum_{n=0}^{\infty} p_{\mu n} b^{r_n} = 0.
\end{equation*}
The same argument applied to $y^{(\upsilon)}$, where $y^{(\upsilon)}_{mn} = 1$ if $n = \upsilon$ and $y^{(\upsilon)}_{mn} = 0$ otherwise, gives the first condition in \eqref{eq:reg_cond}.

(\emph{Sufficiency.}) Suppose that \eqref{eq:reg_cond} holds for all $\mu, \upsilon \in \mathbb{N}_0$, and let $x = (x_{mn})$ be bounded with $P\text{-}\lim_{m,n} x_{mn} = L$. Since $p^*(a,b) < \infty$, the defining series converges absolutely for all $a,b \in (0, R^*)$. Since the normalized transform of a constant sequence is that constant, we may replace $x$ by $(x_{mn} - L)$ and assume $L = 0$. Put $M := \sup_{m,n} |x_{mn}| < \infty$, fix $\varepsilon > 0$, and choose $N \in \mathbb{N}_0$ such that $|x_{mn}| < \varepsilon$ whenever $m,n > N$. Split
\begin{equation*}
    \sum_{m,n=0}^{\infty} p_{mn} x_{mn} a^{q_m} b^{r_n} = S_1(a,b) + S_2(a,b) + S_3(a,b) + S_4(a,b),
\end{equation*}
where the sums run over $\{m,n \le N\}$, $\{m \le N,\, n > N\}$, $\{m > N,\, n \le N\}$, and $\{m,n > N\}$, respectively. Since $S_1+S_2$ is the sum over the finitely many rows $m\le N$,
\begin{equation*}
    \frac{|S_1(a,b) + S_2(a,b)|}{p^*(a,b)} \le M \sum_{m=0}^{N} \frac{a^{q_m}}{p^*(a,b)} \sum_{n=0}^{\infty} p_{mn} b^{r_n} \xrightarrow[a,b \to (R^*)^-]{} 0
\end{equation*}
by the second condition in \eqref{eq:reg_cond}. Similarly, $|S_3(a,b)| / p^*(a,b) \to 0$ by the first condition in \eqref{eq:reg_cond}, applied to the columns $n\le N$. Finally, since $p_{mn} \ge 0$,
\begin{equation*}
    \frac{|S_4(a,b)|}{p^*(a,b)} \le \varepsilon \cdot \frac{1}{p^*(a,b)} \sum_{m,n=0}^{\infty} p_{mn} a^{q_m} b^{r_n} = \varepsilon
\end{equation*}
for all $a,b \in (0, R^*)$. Hence
\begin{equation*}
    \limsup_{a,b \to (R^*)^-} \frac{|S_1(a,b) + S_2(a,b) + S_3(a,b) + S_4(a,b)|}{p^*(a,b)} \le \varepsilon,
\end{equation*}
and letting $\varepsilon \to 0^+$ completes the proof.
\end{proof}

For $q_m=m$, $r_n=n$ and $R^*=1$, Theorem~\ref{thm:regularity} reduces to the criterion of Baron and Tietz \cite{BaronTietz1994}, who also observed that every regular classical method satisfies $p(a,b)\to\infty$ as $a,b\to1^-$. The same holds in general: if $P_{p,q,r}^2$ is regular, then $p^*(a,b)\to\infty$ as $a,b\to(R^*)^-$. Indeed, since $p_{00}a^{q_0}b^{r_0}\le a^{q_0}\sum_{n=0}^{\infty}p_{0n}b^{r_n}$, the second condition in \eqref{eq:reg_cond} with $\mu=0$ gives $p_{00}a^{q_0}b^{r_0}/p^*(a,b)\to0$. Since $a^{q_0}b^{r_0}$ remains bounded away from zero as $a,b\to(R^*)^-$, it follows that $p^*(a,b)\to\infty$.

\begin{remark}\label{rem:regularity_hypotheses}
We note three features of Theorem~\ref{thm:regularity} and of the definition of $P_{p,q,r}^2$.

      (i) \emph{The factors $a^{q_\mu}$ and $b^{r_\upsilon}$ cannot be omitted when $R^* = \infty$.} For $0 < R^* < \infty$, condition \eqref{eq:reg_cond} is unchanged if the factors $a^{q_\mu}$ and $b^{r_\upsilon}$ are omitted, since each of them tends to a finite positive limit as $a,b \to (R^*)^-$. When $R^* = \infty$, the conditions obtained by omitting these factors (the \emph{factor-free} conditions) are still necessary, since $a^{q_\mu}, b^{r_\upsilon} \ge 1$ for $a,b \ge 1$, but they are no longer sufficient. A simple example is $q_m=m$, $r_n=n$, $p_{mn}=1/n!$ for $m\in\{0,1\}$ and $p_{mn}=0$ for $m\ge2$: then $p^*(a,b)=(1+a)e^b$, all factor-free row and column ratios ($1/(1+a)$, $0$, and $1/(\upsilon!\,e^b)$) tend to zero, yet the $P$-null sequence equal to $1$ on the row $m=1$ and $0$ elsewhere is summed to $\lim_{a,b\to\infty}a/(1+a)=1$. The following example shows that this failure persists even for strictly positive weights. Let $q_m = m$, $r_n = n$, and set
    \begin{equation*}
        p_{mn} := \begin{cases}
            \dfrac{1}{n!}, & m \in \{0,1\},\; n \in \mathbb{N}_0, \\[8pt]
            \dfrac{1}{m!(n!)^2}, & m \ge 2,\; n \in \mathbb{N}_0.
        \end{cases}
    \end{equation*}
    Then $p_{mn} > 0$ for all $m,n \in \mathbb{N}_0$, $R^* = \infty$, and
    \begin{equation*}
        p^*(a,b) = (1+a)e^b + (e^a - 1 - a)\phi(b), \qquad \phi(b) := \sum_{n=0}^{\infty} \frac{b^n}{(n!)^2}.
    \end{equation*}
    Every factor-free row ratio tends to zero as $a,b \to \infty$: for $\mu \in \{0,1\}$,
    \begin{equation*}
        \frac{1}{p^*(a,b)} \sum_{n=0}^{\infty} p_{\mu n} b^n = \frac{e^b}{p^*(a,b)} \le \frac{1}{1+a} \to 0,
    \end{equation*}
    and for $\mu \ge 2$,
    \begin{equation*}
        \frac{1}{p^*(a,b)} \sum_{n=0}^{\infty} p_{\mu n} b^n = \frac{\phi(b)}{\mu!\, p^*(a,b)} \le \frac{1}{e^a - 1 - a} \to 0.
    \end{equation*}
    Every factor-free column ratio also tends to zero, since for each fixed $\upsilon \in \mathbb{N}_0$,
    \begin{equation*}
        \frac{1}{p^*(a,b)} \sum_{m=0}^{\infty} p_{m\upsilon} a^m = \frac{\frac{1+a}{\upsilon!} + \frac{e^a - 1 - a}{(\upsilon!)^2}}{(1+a)e^b + (e^a - 1 - a)\phi(b)} \le \frac{1}{\upsilon!\, e^b} + \frac{1}{(\upsilon!)^2 \phi(b)} \to 0,
    \end{equation*}
    because $\phi(b) \ge 1+b \to \infty$. On the other hand, since $\binom{2n}{n} \le 4^n$, we have $\frac{1}{(n!)^2} \le \frac{4^n}{(2n)!}$, and therefore $\phi(b) \le \sum_{n=0}^{\infty} \frac{(2\sqrt{b})^{2n}}{(2n)!} \le e^{2\sqrt{b}}$. Along the path $b = a^2$, $a \to \infty$, this gives $(e^a - 1 - a)\phi(a^2) \le e^{3a}$, so that, for $\mu = 1$,
    \begin{equation*}
        \frac{a}{p^*(a,a^2)} \sum_{n=0}^{\infty} p_{1n} (a^2)^n = \frac{a e^{a^2}}{(1+a)e^{a^2} + (e^a - 1 - a)\phi(a^2)} \ge \frac{1}{1 + a^{-1} + a^{-1} e^{3a - a^2}} \xrightarrow[a \to \infty]{} 1.
    \end{equation*}
    Hence the second condition in \eqref{eq:reg_cond} fails for $\mu = 1$, and by Theorem~\ref{thm:regularity} the method is not regular.
		
    (ii) \emph{The boundedness assumption cannot be dropped.} A Pringsheim-convergent double sequence need not be bounded. For example, for the $P$-null sequence given by $x_{m0} = m$ ($m\in\mathbb{N}_0$) and $x_{mn} = 0$ ($n \ge 1$), the classical double Abel method ($p_{mn} \equiv 1$, $q_m = m$, $r_n = n$, $R^* = 1$) gives the transform $a(1-b)/(1-a)$, which tends to $\infty$ as $a\to1^-$ for each fixed $b\in(0,1)$. Hence the transform has no Pringsheim limit as $a,b \to 1^-$, so this $P$-null sequence is not summable by the regular double Abel method.
		
   (iii) \emph{Integer versus real exponents.} If $(q_m)$ and $(r_n)$ are integer-valued, put $\tilde{p}_{kl} := p_{mn}$ and $\tilde{x}_{kl} := x_{mn}$ if $(k,l) = (q_m - q_0,\, r_n - r_0)$, and $\tilde{p}_{kl} := 0$, $\tilde{x}_{kl} := 0$ otherwise. Then $\tilde{p}_{00} = p_{00} > 0$, and cancelling the common factor $a^{q_0} b^{r_0}$ in the numerator and the denominator of the normalized transform shows that $P_{p,q,r}^2$ applied to $x$ coincides with the classical double power series method $P_{\tilde{p}}^2$ applied to $\tilde{x}$. For general real exponents and $R^*=1$, the substitution $a = e^{-s}$, $b = e^{-t}$ turns $P_{p,q,r}^2$ into a summability method based on a double Dirichlet series. When $R^* = 1$, Lemma~\ref{lem:perturbation} below shows that replacing the exponents by bounded perturbations or by positive multiples of them changes neither the existence nor the value of any density, nor the summability and the limit of any bounded double sequence. Consequently, real exponents whose increments are bounded away from zero are, after multiplication by a suitable positive constant, equivalent in this sense to integer exponents. On the other hand, exponents with $q_{m+1}-q_m \to 0$ do not lie within bounded distance of any strictly increasing integer sequence, even after multiplication by a positive constant (see Remark~\ref{rem:integer_exponents}).
\end{remark}

Unless otherwise stated, $P_{p,q,r}^2$ is assumed to be regular, or, equivalently, to satisfy \eqref{eq:reg_cond}, throughout the remainder of the paper.

\section{$P_{p,q,r}^2$-Statistical and Strong Convergence}\label{sec:statistical}

In this section, we define the density induced by $P_{p,q,r}^2$, the corresponding statistical convergence, strong convergence, and uniform integrability, and we collect their basic properties. Most of these properties are bivariate analogues of known facts for densities induced by regular summability methods with nonnegative weights (see, e.g., \cite{Boos2000, DirikBelen2026, Unver2019, Yildiz2024}) and are stated briefly; the strip lemma below is used in Section~\ref{sec:comparison}.

\begin{definition}\label{def:density_and_stat}
Let $K \subseteq \mathbb{N}_0^2$. The $P_{p,q,r}^2$-density of $K$ is defined by
\begin{equation*}
    \delta_{P_{p,q,r}}^2(K) := \lim_{a,b \to (R^*)^-} \frac{1}{p^*(a,b)} \sum_{(m,n) \in K} p_{mn} a^{q_m} b^{r_n},
\end{equation*}
provided the limit exists. A real double sequence $x = (x_{mn})$ is said to be $P_{p,q,r}^2$-statistically convergent to $L \in \mathbb{R}$, written $st_{P_{p,q,r}}^2\text{-}\lim x_{mn} = L$, if for every $\varepsilon > 0$ the set
\begin{equation*}
    A_{\varepsilon}(x,L) := \{(m,n) \in \mathbb{N}_0^2 : |x_{mn} - L| \ge \varepsilon\}
\end{equation*}
satisfies $\delta_{P_{p,q,r}}^2(A_{\varepsilon}(x,L)) = 0$.
\end{definition}

Since $p_{mn} \ge 0$, the normalized sums in Definition~\ref{def:density_and_stat} lie in $[0,1]$, are monotone and finitely subadditive in $K$, and are additive over disjoint sets. Consequently, $\delta_{P_{p,q,r}}^2(\mathbb{N}_0^2) = 1$, and whenever the densities involved exist, $0 \le \delta_{P_{p,q,r}}^2(K) \le 1$, $\delta_{P_{p,q,r}}^2(K_1) \le \delta_{P_{p,q,r}}^2(K_2)$ for $K_1 \subseteq K_2$, $\delta_{P_{p,q,r}}^2(K_1 \cup K_2) \le \delta_{P_{p,q,r}}^2(K_1) + \delta_{P_{p,q,r}}^2(K_2)$, and $\delta_{P_{p,q,r}}^2(K^c) = 1 - \delta_{P_{p,q,r}}^2(K)$, the existence of $\delta_{P_{p,q,r}}^2(K)$ implying that of $\delta_{P_{p,q,r}}^2(K^c)$. Moreover, every subset of a set of density zero and every finite union of sets of density zero has density zero; in both cases the existence of the density follows from the corresponding inequalities for the normalized sums. In particular, $st_{P_{p,q,r}}^2$-limits are unique, and $st_{P_{p,q,r}}^2$-convergence is linear.

The regularity conditions \eqref{eq:reg_cond} are used in the following lemma, which is needed for Proposition~\ref{prop:inclusion} and in Section~\ref{sec:comparison}. Here a \emph{row} is a set $\{\mu\} \times \mathbb{N}_0$ and a \emph{column} is a set $\mathbb{N}_0 \times \{\upsilon\}$.

\begin{lemma}\label{lem:strips}
Every finite union of rows and every finite union of columns in $\mathbb{N}_0^2$ has $P_{p,q,r}^2$-density zero. Consequently, every finite subset of $\mathbb{N}_0^2$ has $P_{p,q,r}^2$-density zero.
\end{lemma}

\begin{proof}
For $S = \{0,1,\dots,M\} \times \mathbb{N}_0$ ($M \in \mathbb{N}_0$), the second condition in \eqref{eq:reg_cond} gives
\begin{equation*}
    \frac{1}{p^*(a,b)} \sum_{(m,n) \in S} p_{mn} a^{q_m} b^{r_n} = \sum_{m=0}^{M} \frac{a^{q_m}}{p^*(a,b)} \sum_{n=0}^{\infty} p_{mn} b^{r_n} \xrightarrow[a,b \to (R^*)^-]{} 0.
\end{equation*}
The column case follows in the same way from the first condition in \eqref{eq:reg_cond}, and a finite subset of $\mathbb{N}_0^2$ has density zero because it is contained in a finite union of rows.
\end{proof}

\begin{proposition}\label{prop:inclusion}
If a real double sequence $x = (x_{mn})$ satisfies $P\text{-}\lim_{m,n} x_{mn} = L$, then $st_{P_{p,q,r}}^2\text{-}\lim x_{mn} = L$.
\end{proposition}

\begin{proof}
Let $\varepsilon > 0$, and choose $N \in \mathbb{N}_0$ such that $|x_{mn} - L| < \varepsilon$ for all $m,n \ge N$. Then
\begin{equation*}
    A_{\varepsilon}(x,L) \subseteq \big(\{0,\dots,N-1\} \times \mathbb{N}_0\big) \cup \big(\mathbb{N}_0 \times \{0,\dots,N-1\}\big),
\end{equation*}
where both sets on the right are empty if $N = 0$. By Lemma~\ref{lem:strips}, $A_{\varepsilon}(x,L)$ is contained in a finite union of sets of density zero and therefore has density zero.
\end{proof}

\begin{remark}
Unlike Theorem~\ref{thm:regularity}, Proposition~\ref{prop:inclusion} requires no boundedness assumption on $x$. The converse fails in general: for the classical double Abel method ($p_{mn} \equiv 1$, $q_m = m$, $r_n = n$, $R^* = 1$), the sequence $x_{mn} = 1$ for $m = n$ and $x_{mn} = 0$ for $m \neq n$ is $P_{p,q,r}^2$-statistically convergent to $0$, since $(1-a)(1-b)/(1-ab) \le \min\{1-a,\,1-b\} \to 0$ as $a,b \to 1^-$, yet it does not converge in Pringsheim's sense.
\end{remark}

We next recall the Cauchy criterion, strong convergence, and uniform integrability for $P_{p,q,r}^2$.

\begin{definition}\label{def:strong_conv}
A real double sequence $x = (x_{mn})$ is said to be:

    (i) $P_{p,q,r}^2$-statistically Cauchy if for every $\varepsilon > 0$ there exist $M, N \in \mathbb{N}_0$ such that $\delta_{P_{p,q,r}}^2(\{(m,n) \in \mathbb{N}_0^2 : |x_{mn} - x_{MN}| \ge \varepsilon\}) = 0$;
		
    (ii) strongly $P_{p,q,r}^2$-convergent of order $\gamma > 0$ to $L \in \mathbb{R}$ if
    \begin{equation*}
        \lim_{a,b \to (R^*)^-} \frac{1}{p^*(a,b)} \sum_{m,n=0}^{\infty} p_{mn} |x_{mn} - L|^\gamma a^{q_m} b^{r_n} = 0;
    \end{equation*}
    for $\gamma = 1$, we simply say that $x$ is strongly $P_{p,q,r}^2$-convergent to $L$;
		
    (iii) $P_{p,q,r}^2$-uniformly integrable of order $\gamma > 0$ if for every $\varepsilon > 0$ there exist $a_0 \in (0, R^*)$ and $A > 0$ such that
    \begin{equation*}
        \sup_{a_0 \le a,b < R^*} \frac{1}{p^*(a,b)} \sum_{|x_{mn}| \ge c} p_{mn} |x_{mn}|^\gamma a^{q_m} b^{r_n} < \varepsilon
    \end{equation*}
    whenever $c \ge A$.
\end{definition}

The following statements hold for $P_{p,q,r}^2$, with the same proofs as in \cite{Unver2019, Yildiz2024}:

    (a) A double sequence $x = (x_{mn})$ is $P_{p,q,r}^2$-statistically convergent if and only if it is $P_{p,q,r}^2$-statistically Cauchy.
		
    (b) For any $\gamma > 0$, strong $P_{p,q,r}^2$-convergence of order $\gamma$ to $L$ implies $P_{p,q,r}^2$-statistical convergence to $L$; for bounded double sequences, the converse holds as well.

For unbounded double sequences, boundedness in (b) can be replaced by $P_{p,q,r}^2$-uniform integrability of order $\gamma$. The next proposition, a Vitali-type characterization, treats convergence to zero; for convergence to $L$, it applies to the centered sequence $(x_{mn} - L)$.

\begin{proposition}\label{thm:uniform_int_characterization}
Let $x = (x_{mn})$ be a real double sequence and let $\gamma > 0$. Then $x$ is strongly $P_{p,q,r}^2$-convergent of order $\gamma$ to zero if and only if $x$ is $P_{p,q,r}^2$-statistically convergent to zero and $P_{p,q,r}^2$-uniformly integrable of order $\gamma$.
\end{proposition}

\begin{proof}
Suppose $x$ is strongly $P_{p,q,r}^2$-convergent of order $\gamma$ to zero. By Markov's inequality, for every $\varepsilon > 0$ and all $a,b \in (0, R^*)$,
\begin{equation*}
    \frac{1}{p^*(a,b)} \sum_{|x_{mn}| \ge \varepsilon} p_{mn} a^{q_m} b^{r_n} \le \frac{1}{\varepsilon^\gamma p^*(a,b)} \sum_{m,n=0}^{\infty} p_{mn} |x_{mn}|^\gamma a^{q_m} b^{r_n} \xrightarrow[a,b \to (R^*)^-]{} 0,
\end{equation*}
so $st_{P_{p,q,r}}^2\text{-}\lim x_{mn} = 0$. Moreover, given $\varepsilon > 0$, choosing $a_0 \in (0, R^*)$ so that the full normalized sum is at most $\varepsilon/2$ for all $a_0 \le a,b < R^*$ ensures that the supremum over $a_0 \le a,b < R^*$ is at most $\varepsilon/2 < \varepsilon$, verifying $P_{p,q,r}^2$-uniform integrability of order $\gamma$ for any $A > 0$.

Conversely, suppose $st_{P_{p,q,r}}^2\text{-}\lim x_{mn} = 0$ and $x$ is $P_{p,q,r}^2$-uniformly integrable of order $\gamma$. Fix $\varepsilon > 0$ and choose $a_0 \in (0, R^*)$ and $A > 0$ such that
\begin{equation*}
    \sup_{a_0 \le a,b < R^*} \frac{1}{p^*(a,b)} \sum_{|x_{mn}| \ge A} p_{mn} |x_{mn}|^\gamma a^{q_m} b^{r_n} < \frac{\varepsilon}{3}.
\end{equation*}
Set $\eta := (\varepsilon/3)^{1/\gamma}$. By $P_{p,q,r}^2$-statistical convergence to zero, there exists $a_1 \in [a_0, R^*)$ such that for all $a_1 \le a,b < R^*$,
\begin{equation*}
    \frac{1}{p^*(a,b)} \sum_{|x_{mn}| \ge \eta} p_{mn} a^{q_m} b^{r_n} < \frac{\varepsilon}{3 A^\gamma}.
\end{equation*}
Splitting $\mathbb{N}_0^2$ into $\{|x_{mn}| < \eta\} \cap \{|x_{mn}| < A\}$, $\{\eta \le |x_{mn}| < A\}$, and $\{|x_{mn}| \ge A\}$, we obtain for all $a_1 \le a,b < R^*$:
\begin{align*}
    \frac{1}{p^*(a,b)} \sum_{m,n=0}^{\infty} p_{mn} |x_{mn}|^\gamma a^{q_m} b^{r_n}
    &\le \frac{\eta^\gamma}{p^*(a,b)} \sum_{m,n=0}^{\infty} p_{mn} a^{q_m} b^{r_n}
    + \frac{A^\gamma}{p^*(a,b)} \sum_{|x_{mn}| \ge \eta} p_{mn} a^{q_m} b^{r_n} \\
    &\quad + \frac{1}{p^*(a,b)} \sum_{|x_{mn}| \ge A} p_{mn} |x_{mn}|^\gamma a^{q_m} b^{r_n} \\
    &< \frac{\varepsilon}{3} + A^\gamma \left(\frac{\varepsilon}{3 A^\gamma}\right) + \frac{\varepsilon}{3} = \varepsilon.
\end{align*}
Hence $x$ is strongly $P_{p,q,r}^2$-convergent of order $\gamma$ to zero.
\end{proof}

\begin{remark}\label{rem:ui_threshold}
As in \cite{Yildiz2024}, the threshold $a_0$ in Definition~\ref{def:strong_conv}(iii) is allowed to depend on $\varepsilon$, whereas in the single-sequence definitions \cite{DirikBelen2026, Unver2019} the threshold $t_0$ is independent of $\varepsilon$. For single sequences, the two versions are equivalent by Dini's theorem on the compact interval between the two thresholds. For double sequences this argument breaks down, since the corresponding region $\{a_0' \le a < a_0,\ a_0' \le b < R^*\}$ is not compact, and the dependence on $\varepsilon$ cannot be dropped: the version with a fixed threshold is too restrictive for Proposition~\ref{thm:uniform_int_characterization}. Indeed, consider the classical double Abel method, let $(n_k)$ satisfy $n_{k+1} \ge 2n_k \ge 2$, and put $x_{0,n_k} := n_k$ and $x_{mn} := 0$ otherwise. Writing $N := 1/(1-b)$, we have $(1-b)\sum_k n_k b^{n_k} \le \sum_k (n_k/N)\, e^{-n_k/N} \le 3$ for all $b \in (0,1)$, whence
\begin{equation*}
    (1-a)(1-b) \sum_{m,n=0}^{\infty} |x_{mn}|\, a^m b^n \le 3(1-a) \xrightarrow[a,b \to 1^-]{} 0;
\end{equation*}
thus $x$ is strongly convergent to $0$ and, choosing $a_0$ with $3(1-a_0) < \varepsilon$, uniformly integrable in the sense of Definition~\ref{def:strong_conv}(iii). On the other hand, for every fixed $a_0 \in (0,1)$ and every $c > 0$, taking $a = a_0$ and $b = 1 - 1/n_k$ with $n_k \ge c$ shows that
\begin{equation*}
    \sup_{a_0 \le a,b < 1} (1-a)(1-b) \sum_{|x_{mn}| \ge c} |x_{mn}|\, a^m b^n \ge (1-a_0)\Big(1 - \frac{1}{n_k}\Big)^{n_k} \ge \frac{1-a_0}{4}
\end{equation*}
for all sufficiently large $k$, so the condition with a fixed threshold fails.
\end{remark}

\begin{remark}
For $\gamma = 1$, $q_m = m$, and $r_n = n$, Proposition~\ref{thm:uniform_int_characterization} reduces to the characterization in \cite{Yildiz2024}, the double-sequence analogue of the characterizations in \cite{Unver2019, UnverBayram2022}; see also \cite{DirikBelen2026} for single sequences with exponents $(q_t)$ and \cite{OrdCabrera2022} for random variables. The case of arbitrary $\gamma > 0$ reduces to the case $\gamma = 1$ applied to $(|x_{mn}|^\gamma)$.
\end{remark}

\section{Comparison with Classical Power Series and Weighted Mean Methods}\label{sec:comparison}

This section examines how the exponents $(q_m)$ and $(r_n)$ affect the $P_{p,q,r}^2$-density and $P_{p,q,r}^2$-statistical convergence. We first show that, if the weight sequence may depend on the double sequence under consideration, replacing the integer exponents by real ones does not enlarge the class of double sequences that are statistically convergent with respect to some regular classical double power series method.

\begin{proposition}\label{prop:union_equivalence}
Let $x = (x_{mn})$ be a real double sequence and $L \in \mathbb{R}$. The following statements are equivalent:

    (i) (i) There exists a regular method $P_{p,q,r}^2$ such that $st_{P_{p,q,r}}^2\text{-}\lim x_{mn} = L$.
		
    (ii) There exists a regular classical double power series method $P_{p'}^2$ (with $q'_m = m$, $r'_n = n$, $R' = 1$, and strictly positive weights $p'_{mn} > 0$) such that $st_{P_{p'}}^2\text{-}\lim x_{mn} = L$.
		
    (iii) There exist strictly increasing sequences $(m_k)_{k \ge 1}$ and $(n_k)_{k \ge 1}$ in $\mathbb{N}_0$ such that $\lim_{k \to \infty} x_{m_k n_k} = L$.
\end{proposition}

\begin{proof}
The implication (ii) $\Rightarrow$ (i) is immediate.

To prove (i) $\Rightarrow$ (iii), assume $st_{P_{p,q,r}}^2\text{-}\lim x_{mn} = L$ for some regular method $P_{p,q,r}^2$. We construct $(m_k, n_k)$ inductively. For $k = 1$, Lemma~\ref{lem:strips} and the stability of the zero-density ideal under finite unions imply that
\begin{equation*}
    A_{1}(x, L) \cup \big(\{0\} \times \mathbb{N}_0\big) \cup \big(\mathbb{N}_0 \times \{0\}\big)
\end{equation*}
has $P_{p,q,r}^2$-density zero; its complement is therefore nonempty, so we may pick $(m_1, n_1)$ with $m_1, n_1 \ge 1$ and $|x_{m_1 n_1} - L| < 1$. Given $(m_{k-1}, n_{k-1})$, the set
\begin{equation*}
    A_{1/k}(x, L) \cup \big(\{0,\dots,m_{k-1}\} \times \mathbb{N}_0\big) \cup \big(\mathbb{N}_0 \times \{0,\dots,n_{k-1}\}\big)
\end{equation*}
likewise has $P_{p,q,r}^2$-density zero, so we may choose $(m_k, n_k)$ outside it, ensuring $m_k > m_{k-1}$, $n_k > n_{k-1}$, and $|x_{m_k n_k} - L| < 1/k$. Thus $\lim_{k \to \infty} x_{m_k n_k} = L$.

To prove (iii) $\Rightarrow$ (ii), let $(m_k)_{k \ge 1}$ and $(n_k)_{k \ge 1}$ be strictly increasing with $\lim_{k \to \infty} x_{m_k n_k} = L$; discarding at most the first term if needed, assume $m_1, n_1 \ge 1$. Put $S := \{(m_k, n_k) : k \ge 1\}$ and define strictly positive weights
\begin{equation*}
    p'_{mn} := \begin{cases}
        1, & (m,n) \in S, \\
        2^{-(m+n)}, & (m,n) \notin S.
    \end{cases}
\end{equation*}
Then $p'_{00} = 1$, and for all $a,b \in (0,1)$,
\begin{equation*}
    p'(a,b) = \sum_{k=1}^{\infty} a^{m_k} b^{n_k} + \sum_{(m,n) \notin S} 2^{-(m+n)} a^m b^n \le \sum_{k=1}^{\infty} (ab)^k + 4 < \infty,
\end{equation*}
while $p'(a,b) \ge \sum_{k=1}^{K} a^{m_k} b^{n_k} \to K$ as $a,b \to 1^-$ for every $K \in \mathbb{N}$, so $p'(a,b) \to \infty$ as $a,b \to 1^-$ and $R' = 1$. Since $(m_k)$ is strictly increasing, each row $\{\mu\} \times \mathbb{N}_0$ contains at most one element of $S$, giving $\sum_{n=0}^{\infty} p'_{\mu n} b^n \le 1 + \sum_{n=0}^{\infty} 2^{-(\mu+n)} \le 3$. Thus $a^\mu p'(a,b)^{-1} \sum_{n=0}^{\infty} p'_{\mu n} b^n \le 3/p'(a,b) \to 0$, and similarly for columns, so $P_{p'}^2$ is regular by Theorem~\ref{thm:regularity}. Finally, for any $\varepsilon > 0$, choose $k_0 \in \mathbb{N}$ such that $|x_{m_k n_k} - L| < \varepsilon$ for all $k > k_0$. Then $|A_{\varepsilon}(x,L) \cap S| \le k_0$, whence
\begin{equation*}
    \frac{1}{p'(a,b)} \sum_{(m,n) \in A_{\varepsilon}(x,L)} p'_{mn} a^m b^n \le \frac{k_0 + 4}{p'(a,b)} \xrightarrow[a,b \to 1^-]{} 0.
\end{equation*}
Consequently, $st_{P_{p'}}^2\text{-}\lim x_{mn} = L$.
\end{proof}

\begin{remark}
Proposition~\ref{prop:union_equivalence} shows that no double sequence can be $P_{p,q,r}^2$-statistically convergent while failing to be $P_{p'}^2$-statistically convergent for \emph{all} classical weight sequences $p'$. The proposition concerns statistical convergence only. Whether the union of the ordinary summability domains over all methods $P_{p,q,r}^2$ coincides with the corresponding union over all classical methods is not settled by the argument above, since a $P_{p,q,r}^2$-summable double sequence need not have a subsequence $(x_{m_k n_k})$, with $(m_k)$ and $(n_k)$ strictly increasing, that converges to its $P_{p,q,r}^2$-limit. Accordingly, we fix the weight sequence $p$ and investigate how varying $(q_m)$ and $(r_n)$ affects the $P_{p,q,r}^2$-density and $P_{p,q,r}^2$-statistical convergence.
\end{remark}

Throughout the rest of this section, we assume $R^* = 1$. For a fixed weight sequence, this is a genuine restriction: the substitution $a = R^* a'$, $b = R^* b'$ reduces a finite $R^*$ to $1$ only at the cost of replacing $p_{mn}$ by $p_{mn} (R^*)^{q_m + r_n}$, which depends on the exponents. We first show that bounded perturbations and positive multiples of the exponents leave the densities and the summability of bounded double sequences unchanged.

\begin{lemma}\label{lem:perturbation}
Let $p = (p_{mn})$ be a fixed nonnegative weight sequence with $p_{00} > 0$, and let $(q_m), (r_n)$ and $(q'_m), (r'_n)$ be strictly increasing sequences of nonnegative real numbers tending to $\infty$ such that $p^*_{q,r}(a,b) := \sum_{m,n=0}^{\infty} p_{mn} a^{q_m} b^{r_n}$ has convergence radius $R^* = 1$.

    (i) If $\sup_{m \in \mathbb{N}_0} |q_m - q'_m| \le c$ and $\sup_{n \in \mathbb{N}_0} |r_n - r'_n| \le c$ for some $c \ge 0$, then $p^*_{q',r'}(a,b)$ also has convergence radius $1$, $P_{p,q',r'}^2$ is regular if and only if $P_{p,q,r}^2$ is regular, and the two methods have identical densities (in both existence and value), identical statistical convergence classes, and identical bounded summability domains and limits.
		
    (ii) For any constants $c_1, c_2 > 0$, replacing $(q_m, r_n)$ by $(c_1 q_m, c_2 r_n)$ leaves $R^* = 1$, regularity, all densities, statistical convergence, and summability unchanged.

\end{lemma}

\begin{proof}
(i) For all $a,b \in (0,1)$ and all $m,n \in \mathbb{N}_0$, the hypothesis gives
\begin{equation*}
    (ab)^c a^{q'_m} b^{r'_n} \le a^{q_m} b^{r_n} \le (ab)^{-c} a^{q'_m} b^{r'_n}.
\end{equation*}
Multiplying by $p_{mn}$ and summing shows that $(ab)^c p^*_{q',r'}(a,b) \le p^*_{q,r}(a,b) \le (ab)^{-c} p^*_{q',r'}(a,b)$ for $a,b \in (0,1)$. More generally, with $\kappa(a,b) := \big(\max\{a, a^{-1}\} \max\{b, b^{-1}\}\big)^c$ we have $\kappa(a,b)^{-1} a^{q'_m} b^{r'_n} \le a^{q_m} b^{r_n} \le \kappa(a,b)\, a^{q'_m} b^{r'_n}$ for all $a,b > 0$, so the two series converge at exactly the same points of $(0,\infty)^2$; in particular, $p^*_{q',r'}$ also has convergence radius $1$. Likewise, for every fixed $\mu \in \mathbb{N}_0$,
\begin{equation*}
    \frac{a^{q_\mu}}{p^*_{q,r}(a,b)} \sum_{n=0}^{\infty} p_{\mu n} b^{r_n}
    \le (ab)^{-2c} \frac{a^{q'_\mu}}{p^*_{q',r'}(a,b)} \sum_{n=0}^{\infty} p_{\mu n} b^{r'_n},
\end{equation*}
and similarly with $(q,r)$ and $(q',r')$ interchanged, and for columns; since $(ab)^{-2c} \to 1$ as $a,b \to 1^-$, Theorem~\ref{thm:regularity} yields the equivalence of regularity.

For any $K \subseteq \mathbb{N}_0^2$, let $\mu_{q,r}(K; a,b) := p^*_{q,r}(a,b)^{-1} \sum_{(m,n) \in K} p_{mn} a^{q_m} b^{r_n} \in [0,1]$. The two-sided bound implies $(ab)^{2c} \mu_{q',r'}(K;a,b) \le \mu_{q,r}(K;a,b) \le (ab)^{-2c} \mu_{q',r'}(K;a,b)$, whence
\begin{equation*}
    \big|\mu_{q,r}(K; a,b) - \mu_{q',r'}(K; a,b)\big| \le (ab)^{-2c} - 1 \xrightarrow[a,b \to 1^-]{} 0.
\end{equation*}
Thus $\delta_{P_{p,q,r}}^2(K)$ and $\delta_{P_{p,q',r'}}^2(K)$ coincide in both existence and value, and the statistical convergence classes are identical. Finally, for a double sequence $x$ let $\tau_{q,r}(x; a,b) := p^*_{q,r}(a,b)^{-1} \sum_{m,n=0}^{\infty} p_{mn} x_{mn} a^{q_m} b^{r_n}$ denote its normalized transform. For any bounded double sequence $x$ with $|x_{mn}| \le M$, put $y_{mn} := x_{mn} + M \in [0, 2M]$. Since the normalized transform of a constant sequence is that constant, the two-sided bound gives
\begin{equation*}
    \big|\tau_{q,r}(x; a,b) - \tau_{q',r'}(x; a,b)\big| = \big|\tau_{q,r}(y; a,b) - \tau_{q',r'}(y; a,b)\big| \le 2M\big((ab)^{-2c} - 1\big) \xrightarrow[a,b \to 1^-]{} 0.
\end{equation*}
Hence the bounded summability domains and limits coincide.

(ii) This follows immediately from the order-preserving change of variables $u = a^{c_1}$, $v = b^{c_2}$, which maps $(0,1)^2$ onto $(0,1)^2$ and preserves the Pringsheim limit $a,b \to 1^-$.
\end{proof}

\begin{remark}\label{rem:integer_exponents}
Suppose that $\inf_m (q_{m+1} - q_m) > 0$ and $\inf_n (r_{n+1} - r_n) > 0$, and choose $c_1, c_2 > 0$ such that $c_1(q_{m+1} - q_m) \ge 1$ and $c_2(r_{n+1} - r_n) \ge 1$ for all $m,n$. Then $s_m := \lfloor c_1 q_m \rfloor$ and $t_n := \lfloor c_2 r_n \rfloor$ are strictly increasing integer sequences with $|s_m - c_1 q_m| < 1$ and $|t_n - c_2 r_n| < 1$. By Lemma~\ref{lem:perturbation}, for $R^* = 1$ the methods $P_{p,q,r}^2$ and $P_{p,s,t}^2$ have the same densities and the same summability domains on bounded double sequences, with the same limits. If, on the other hand, $q_{m+1} - q_m \to 0$, then $q_m / m \to 0$, so for no $c > 0$ does $(c q_m)$ lie within bounded distance of a strictly increasing integer sequence. Such exponents need not produce new statistical convergence classes; for instance, by Corollary~\ref{cor:regular_exponents} below, $q_m = \sqrt{m}$ does not do so under unit weights. Bounded $P_{p,q,r}^2$-summability can nevertheless be related to a classical method. The proof of Lemma~\ref{lem:perturbation}(i) does not use the monotonicity of $(q'_m)$ and $(r'_n)$, so it applies to $s_m := \lfloor q_m \rfloor$ and $t_n := \lfloor r_n \rfloor$. Grouping the finitely many indices $(m,n)$ with the same $(s_m - s_0,\, t_n - t_0) = (k,l)$ yields the classical double power series method with weights $W_{kl} := \sum_{s_m - s_0 = k,\; t_n - t_0 = l} p_{mn}$, where $W_{00} \ge p_{00} > 0$, applied to the block averages $\xi_{kl} := W_{kl}^{-1} \sum_{s_m - s_0 = k,\; t_n - t_0 = l} p_{mn} x_{mn}$, with $\xi_{kl} := 0$ whenever $W_{kl} = 0$.
\end{remark}

For a fixed weight sequence $p = (p_{mn})$ with $p_{00} > 0$, define the partial sums
\begin{equation*}
    P_{mn} := \sum_{k=0}^{m} \sum_{l=0}^{n} p_{kl}, \qquad P_{mn}(K) := \sum_{\substack{0 \le k \le m,\; 0 \le l \le n \\ (k,l) \in K}} p_{kl} \qquad (K \subseteq \mathbb{N}_0^2).
\end{equation*}
A double sequence $x = (x_{mn})$ is said to be $(\bar{N},p)$-summable to $L$ if $P\text{-}\lim_{m,n} P_{mn}^{-1} \sum_{k=0}^{m} \sum_{l=0}^{n} p_{kl} x_{kl} = L$. The $(\bar{N},p)$-weighted double density, which is independent of $(q_m)$ and $(r_n)$, is defined by
\begin{equation*}
    \delta_{\bar{N},p}^2(K) := P\text{-}\lim_{m,n \to \infty} \frac{P_{mn}(K)}{P_{mn}},
\end{equation*}
provided the Pringsheim limit exists; accordingly, $x = (x_{mn})$ is $(\bar{N},p)$-statistically convergent to $L$ if $\delta_{\bar{N},p}^2(A_\varepsilon(x,L)) = 0$ for every $\varepsilon > 0$. When $p_{mn} \equiv 1$, $(\bar{N},p)$ is the Ces\`{a}ro method $(C,1,1)$ and $\delta_{\bar{N},1}^2$ coincides with M\'{o}ricz's double natural density $\delta_2$.

The next theorem extends Kwee's inclusion theorem \cite{Kwee} from single to double sequences, and the corresponding inclusion of Baron and Stadtm\"{u}ller \cite{baron} from integer to real exponents. As in Kwee's theorem, regularity is not needed. For general exponent sequences, Abel summation expresses the series $p^*(a,b)$ in terms of the differences $a^{q_i} - a^{q_{i+1}}$ and $b^{r_j} - b^{r_{j+1}}$; for $q_m = m$ and $r_n = n$, this reduces to the identity $p(x,y) = (1-x)(1-y)\sum_{m,n} P_{mn} x^m y^n$ used in \cite{baron}.

\begin{theorem}\label{thm:inclusion_weighted}
Let $P_{p,q,r}^2$ be a power series method with real exponents and $R^* = 1$, not necessarily regular.

    (i) Every bounded double sequence $x = (x_{mn})$ that is $(\bar{N},p)$-summable to $L \in \mathbb{R}$ is $P_{p,q,r}^2$-summable to $L$.
		
    (ii) In particular, if $K \subseteq \mathbb{N}_0^2$ satisfies $\delta_{\bar{N},p}^2(K) = d$, then $\delta_{P_{p,q,r}}^2(K) = d$; hence $(\bar{N},p)$-statistical convergence implies $P_{p,q,r}^2$-statistical convergence.

\end{theorem}

\begin{proof}
(i) Let $x = (x_{mn})$ satisfy $|x_{mn}| \le M$ for all $m,n \in \mathbb{N}_0$, and put $t_{ij} := P_{ij}^{-1} \sum_{k=0}^{i} \sum_{l=0}^{j} p_{kl} x_{kl}$, so that $|t_{ij}| \le M$ and $P\text{-}\lim_{i,j} t_{ij} = L$ (hence $|L| \le M$). Fix $a,b \in (0,1)$ and set $u_k := a^{q_k}$ and $v_l := b^{r_l}$. Since $(q_k)$ and $(r_l)$ increase strictly to $\infty$, the forward differences $\Delta u_i := u_i - u_{i+1}$ and $\Delta v_j := v_j - v_{j+1}$ are strictly positive and satisfy $u_k = \sum_{i=k}^{\infty} \Delta u_i$ and $v_l = \sum_{j=l}^{\infty} \Delta v_j$. Because
\begin{equation*}
    \sum_{k,l=0}^{\infty} \sum_{i=k}^{\infty} \sum_{j=l}^{\infty} p_{kl} |x_{kl}| \Delta u_i \Delta v_j
    = \sum_{k,l=0}^{\infty} p_{kl} |x_{kl}| u_k v_l \le M p^*(a,b) < \infty,
\end{equation*}
Fubini's theorem yields
\begin{equation*}
    \sum_{k,l=0}^{\infty} p_{kl} x_{kl} a^{q_k} b^{r_l}
    = \sum_{i,j=0}^{\infty} \Delta u_i \Delta v_j \sum_{k=0}^{i} \sum_{l=0}^{j} p_{kl} x_{kl}
    = \sum_{i,j=0}^{\infty} P_{ij} t_{ij} \Delta u_i \Delta v_j.
\end{equation*}
Taking $x_{kl} \equiv 1$ gives $p^*(a,b) = \sum_{i,j=0}^{\infty} P_{ij} \Delta u_i \Delta v_j$. Setting $w_{ij}(a,b) := P_{ij} \Delta u_i \Delta v_j / p^*(a,b) > 0$, we have $\sum_{i,j=0}^{\infty} w_{ij}(a,b) = 1$ and
\begin{equation*}
    \frac{1}{p^*(a,b)} \sum_{k,l=0}^{\infty} p_{kl} x_{kl} a^{q_k} b^{r_l} - L = \sum_{i,j=0}^{\infty} w_{ij}(a,b) (t_{ij} - L).
\end{equation*}
Fix $N \in \mathbb{N}_0$. For $k \le N$, we have $\sum_{i=k}^{N} \Delta u_i = u_k - u_{N+1} = u_k\big(1 - a^{q_{N+1} - q_k}\big) \le u_k\big(1 - a^{q_{N+1} - q_0}\big)$. Hence, by Tonelli's theorem,
\begin{align*}
    \sum_{i=0}^{N} \sum_{j=0}^{\infty} w_{ij}(a,b)
    &= \frac{1}{p^*(a,b)} \sum_{k=0}^{N} \left(\sum_{i=k}^{N} \Delta u_i\right) \sum_{l=0}^{\infty} p_{kl} \left(\sum_{j=l}^{\infty} \Delta v_j\right) \\
    &\le \big(1 - a^{q_{N+1} - q_0}\big) \frac{1}{p^*(a,b)} \sum_{k=0}^{N} \sum_{l=0}^{\infty} p_{kl} u_k v_l \le 1 - a^{q_{N+1} - q_0},
\end{align*}
which tends to $0$ as $a \to 1^-$, uniformly in $b$. Similarly, $\sum_{i=0}^{\infty} \sum_{j=0}^{N} w_{ij}(a,b) \le 1 - b^{r_{N+1} - r_0}$.

Now fix $\varepsilon > 0$ and choose $N \in \mathbb{N}_0$ such that $|t_{ij} - L| < \varepsilon$ for all $i,j > N$. Since $|t_{ij} - L| \le 2M$ for all $i,j$,
\begin{equation*}
    \left|\frac{1}{p^*(a,b)} \sum_{k,l=0}^{\infty} p_{kl} x_{kl} a^{q_k} b^{r_l} - L\right|
    \le 2M\big(1 - a^{q_{N+1} - q_0}\big) + 2M\big(1 - b^{r_{N+1} - r_0}\big) + \varepsilon.
\end{equation*}
Passing to the upper limit as $a,b \to 1^-$ and letting $\varepsilon \to 0^+$ establishes $P_{p,q,r}^2\text{-}\lim x_{mn} = L$.

(ii) This follows by applying (i) to the characteristic sequence $x_{mn} = \chi_K(m,n)$ of $K$.
\end{proof}

We next give a sufficient condition under which the converse holds for sets of density zero; this gives a partial answer to the bivariate analogue of the question raised in \cite{DirikBelen2026}. Define the weighted counting function
\begin{equation*}
    \Pi(X, Y) := \sum_{\substack{m,n \in \mathbb{N}_0 \\ q_m \le X,\; r_n \le Y}} p_{mn} \qquad (X, Y \ge 0).
\end{equation*}
Because $(q_m)$ and $(r_n)$ are strictly increasing, $q_m \le q_M \iff m \le M$ and $r_n \le r_N \iff n \le N$, so $\Pi(q_M, r_N) = P_{MN}$ for all $M, N \in \mathbb{N}_0$.

\begin{theorem}\label{thm:doubling_equiv}
Let $P_{p,q,r}^2$ be a power series method with real exponents and $R^* = 1$, not necessarily regular. Suppose there exist constants $C \ge 1$, $X_0 > q_0$, and $Y_0 > r_0$ such that $\Pi$ satisfies the bivariate doubling condition
\begin{equation}\label{eq:doubling}
    \Pi(2X, Y) \le C\, \Pi(X, Y) \quad \text{and} \quad \Pi(X, 2Y) \le C\, \Pi(X, Y) \qquad \text{for all } X \ge X_0,\; Y \ge Y_0.
\end{equation}
Then, for every $K \subseteq \mathbb{N}_0^2$,
\begin{equation*}
    \delta_{P_{p,q,r}}^2(K) = 0 \iff \delta_{\bar{N},p}^2(K) = 0.
\end{equation*}
In particular, $P_{p,q,r}^2$-statistical convergence coincides with $(\bar{N},p)$-statistical convergence.
\end{theorem}

\begin{proof}
The implication $(\Leftarrow)$ follows from Theorem~\ref{thm:inclusion_weighted}(ii). For $(\Rightarrow)$, assume $\delta_{P_{p,q,r}}^2(K) = 0$.

For any $s, t > 0$, using $e^{-s q_m} = \int_{q_m}^{\infty} s e^{-sx}\,dx$, $e^{-t r_n} = \int_{r_n}^{\infty} t e^{-ty}\,dy$, and Tonelli's theorem gives
\begin{equation*}
    p^*(e^{-s}, e^{-t}) = \int_{0}^{\infty} \int_{0}^{\infty} s t e^{-sx - ty} \Pi(x, y)\,dx\,dy.
\end{equation*}
For $X \ge X_0$ and $Y \ge Y_0$, setting $s = 1/X$, $t = 1/Y$ and substituting $x = Xu$, $y = Yv$ yields
\begin{equation*}
    p^*(e^{-1/X}, e^{-1/Y}) = \int_{0}^{\infty} \int_{0}^{\infty} e^{-u - v} \Pi(Xu, Yv)\,du\,dv.
\end{equation*}
For arbitrary $u, v > 0$, put $\tilde{u} := \max\{u, 1\}$ and $\tilde{v} := \max\{v, 1\}$. Let $k, l \in \mathbb{N}_0$ be the smallest integers such that $\tilde{u} \le 2^k$ and $\tilde{v} \le 2^l$; then $2^k \le 2\tilde{u}$ and $2^l \le 2\tilde{v}$. Since $\Pi$ is nondecreasing in each coordinate and $X \ge X_0$, $Y 2^l \ge Y \ge Y_0$, iterating \eqref{eq:doubling} gives
\begin{equation*}
    \Pi(Xu, Yv) \le \Pi(X\tilde{u}, Y\tilde{v}) \le \Pi(X 2^k, Y 2^l) \le C^{k+l} \Pi(X, Y).
\end{equation*}
Setting $\theta := \log_2 C \ge 0$, we have $C^k = (2^k)^\theta \le (2\tilde{u})^\theta = C \tilde{u}^\theta \le C(1+u)^\theta$ and similarly $C^l \le C(1+v)^\theta$. Consequently,
\begin{equation}\label{eq:pstar_upper}
    p^*(e^{-1/X}, e^{-1/Y}) \le C_0\, \Pi(X, Y) \qquad (X \ge X_0,\; Y \ge Y_0),
\end{equation}
where $C_0 := C^2 \big(\int_{0}^{\infty} e^{-u}(1+u)^\theta\,du\big)^2 < \infty$.

Now let $M, N \in \mathbb{N}_0$ be large enough that $q_M \ge X_0$ and $r_N \ge Y_0$, and set $a_M := e^{-1/q_M}$ and $b_N := e^{-1/r_N}$. For all $(m,n) \in K$ with $m \le M$ and $n \le N$, we have $q_m \le q_M$ and $r_n \le r_N$, so $a_M^{q_m} b_N^{r_n} \ge e^{-2}$. Combining this with \eqref{eq:pstar_upper} and $\Pi(q_M, r_N) = P_{MN}$, we obtain
\begin{equation*}
    0 \le \frac{P_{MN}(K)}{P_{MN}}
    \le \frac{e^2}{P_{MN}} \sum_{(m,n) \in K} p_{mn} a_M^{q_m} b_N^{r_n}
    \le C_0 e^2 \cdot \frac{1}{p^*(a_M, b_N)} \sum_{(m,n) \in K} p_{mn} a_M^{q_m} b_N^{r_n}.
\end{equation*}
Since $q_M, r_N \to \infty$ implies $a_M, b_N \to 1^-$ as $M, N \to \infty$, the hypothesis $\delta_{P_{p,q,r}}^2(K) = 0$ forces $P\text{-}\lim_{M,N} P_{MN}(K)/P_{MN} = 0$, that is, $\delta_{\bar{N},p}^2(K) = 0$.
\end{proof}

\begin{remark}
The idea of the proof of Theorem~\ref{thm:doubling_equiv} is classical. For single sequences and $q_n = n$, the quantities $D_n := \inf_{0<x<1} p(x)x^{-n}$ satisfy $P_n \le D_n$, and $D_n = O(P_n)$ if and only if $P_{2n} = O(P_n)$ (see \cite{baron} and the references therein, in particular \cite{KratzStadtmuller1989}). Since $\sum_{k \le n} p_k s_k \le D_n\, p(x_n)^{-1} \sum_{k=0}^{\infty} p_k s_k x_n^k$ for every nonnegative sequence $(s_k)$, where $x_n \in (0,1)$ attains the infimum and $x_n \to 1^-$, the condition $P_{2n} = O(P_n)$ ensures that every nonnegative sequence summable to $0$ by the power series method is also $(\bar{N},p)$-summable to $0$; for Tauberian theorems relating weighted mean and power series methods, see also \cite{BorweinMeir1987}. For double sequences with $q_m = m$ and $r_n = n$, Baron and Stadtm\"{u}ller \cite{baron} proved, via a Laplace transform representation of the type used above, that $P_p^2$ and $(\bar{N},p)$ are equivalent on bounded double sequences under conditions of regular variation on the weight sums. Theorem~\ref{thm:doubling_equiv} extends this idea to arbitrary real exponents, with the weight sums replaced by the counting function $\Pi$; it requires only the weaker condition \eqref{eq:doubling}, but yields the equality of the zero-density ideals rather than equivalence on all bounded double sequences.

For a general weight sequence $p$, Theorem~\ref{thm:doubling_equiv} compares $P_{p,q,r}^2$ with $(\bar{N},p)$. The equality of $P_{p,q,r}^2$- and classical $P_p^2$-statistical convergence follows whenever, in addition, the classical series $p(a,b)$ has convergence radius $1$ and the classical counting function $(X,Y) \mapsto P_{\lfloor X \rfloor, \lfloor Y \rfloor}$ satisfies \eqref{eq:doubling}; for $p_{mn} \equiv 1$, both conditions hold.
\end{remark}

\begin{corollary}\label{cor:regular_exponents}
Let $p_{mn} \equiv 1$ for all $m,n \in \mathbb{N}_0$. If each of $(q_m)$ and $(r_n)$ is a power-type sequence ($q_m = m^\alpha$, $\alpha > 0$) or an exponential sequence ($q_m = \lambda^m$, $\lambda > 1$), then $P_{1,q,r}^2$ is regular with $R^* = 1$, and $P_{1,q,r}^2$-statistical convergence coincides with both M\'{o}ricz's double statistical convergence and classical double Abel ($P_1^2$) statistical convergence.
\end{corollary}

\begin{proof}
For $p_{mn} \equiv 1$, we have $\Pi(X, Y) = N_q(X) N_r(Y)$, where $N_q(X) := |\{m \in \mathbb{N}_0 : q_m \le X\}|$ and $N_r(Y) := |\{n \in \mathbb{N}_0 : r_n \le Y\}|$. For $q_m = m^\alpha$, $N_q(X) = \lfloor X^{1/\alpha} \rfloor + 1$ satisfies $N_q(2X) \le (2^{1/\alpha}+1)N_q(X)$ for $X \ge 1$; for $q_m = \lambda^m$, $N_q(X) = \lfloor \log_\lambda X \rfloor + 1$ satisfies $N_q(2X) \le (1 + \lceil \log_\lambda 2 \rceil)N_q(X)$ for $X \ge 1$. Moreover, in both cases $\sum_{m=0}^{\infty} a^{q_m} < \infty$ for $a \in (0,1)$ and this series diverges as $a \to 1^-$, so $p^*(a,b)$ factors as a product of two diverging series and \eqref{eq:reg_cond} holds. The claim follows from Theorem~\ref{thm:doubling_equiv} applied to $(q_m, r_n)$ and to $(m, n)$.
\end{proof}

By Corollary~\ref{cor:regular_exponents}, with unit weights, exponents such as $m^2$ or $2^m$ produce no new statistical convergence class. More generally, by Theorem~\ref{thm:doubling_equiv}, with unit weights and $R^* = 1$, $P_{1,q,r}^2$-statistical convergence can be strictly stronger than classical double Abel statistical convergence only if the doubling condition \eqref{eq:doubling} fails. The doubling condition plays a role similar to that of the condition $\limsup_r k_r/k_{r-1} < \infty$ in lacunary statistical convergence \cite{FridyOrhan1993}. The following example shows that such a strict inclusion does occur.

\begin{example}\label{ex:strict_separation}
Set $p_{mn} \equiv 1$ for all $m,n \in \mathbb{N}_0$. Define the block endpoints $T_0 := 0$ and $T_k := 2^{k^2}$ for $k \in \mathbb{N}$, and partition $\mathbb{N}_0$ into blocks $B_k := [T_{k-1}, T_k) \cap \mathbb{N}_0$ of length $\ell_k := T_k - T_{k-1}$. For every $k \ge 2$, $T_{k-1}/T_k = 2^{-(2k-1)} \le 1/8$, so $\frac{7}{8} T_k \le \ell_k < T_k$. Define the exponent sequences by
\begin{equation}\label{eq:block_exponents}
    q_m := T_k^2 + (m - T_{k-1}) \quad \text{for } m \in B_k \quad (k \in \mathbb{N}), \qquad r_n := q_n.
\end{equation}

Within each block $B_k$, $q_m$ increases by $1$ per step. At block boundaries, $q_{T_k - 1} = T_k^2 + \ell_k - 1 < T_k^2 + T_k < 64 T_k^2 \le 4^{2k+1} T_k^2 = T_{k+1}^2 = q_{T_k}$ for all $k \ge 1$. Hence $(q_m)$ is strictly increasing and $q_m \to \infty$. Since $q_m \ge T_k^2 > m$ for every $m \in B_k$, the series $F(a) := \sum_{m=0}^{\infty} a^{q_m}$ converges for all $a \in (0,1)$ and diverges to $\infty$ as $a \to 1^-$. Consequently, $p^*(a,b) = F(a)F(b)$ has $R^* = 1$, and
\begin{equation*}
    \frac{a^{q_\mu}}{p^*(a,b)} \sum_{n=0}^{\infty} b^{r_n} = \frac{a^{q_\mu}}{F(a)} \xrightarrow[a,b \to 1^-]{} 0, \qquad
    \frac{b^{r_\upsilon}}{p^*(a,b)} \sum_{m=0}^{\infty} a^{q_m} = \frac{b^{r_\upsilon}}{F(b)} \xrightarrow[a,b \to 1^-]{} 0,
\end{equation*}
so $P_{1,q,q}^2$ is regular by Theorem~\ref{thm:regularity}.

Next, for each $k \ge 2$, put $S_k := \lfloor \sqrt{T_{k-1} T_k} \rfloor$. Since $\sqrt{T_{k-1} T_k} = 2^{k - 1/2} T_{k-1} > 2 T_{k-1}$ and $2 S_k \le 2\sqrt{T_{k-1} T_k} = 2^{-(k - 3/2)} T_k < T_k$, we have $[S_k, 2S_k) \cap \mathbb{N}_0 \subset B_k$ for all $k \ge 2$. Define
\begin{equation}\label{eq:exceptional_set}
    G := \bigcup_{k=2}^{\infty} \big([S_k, 2S_k) \cap \mathbb{N}_0\big), \qquad \mathcal{E} := G \times G \subseteq \mathbb{N}_0^2,
\end{equation}
and put $z_{mn} := \chi_{\mathcal{E}}(m,n)$. Along $\nu_k := 2S_k - 1$, we have $|\mathcal{E} \cap \{0,\dots,\nu_k\}^2|/(\nu_k+1)^2 \ge (S_k/(2S_k))^2 = 1/4$, so $\mathcal{E}$ does not have double natural density zero. On the other hand, since $G \cap [0, T_k) \subseteq [0, T_{k-1}) \cup [S_k, 2S_k)$, along $\nu'_k := T_k - 1$ we obtain
\begin{equation*}
    \frac{|G \cap [0, T_k)|}{T_k} \le \frac{T_{k-1} + S_k}{T_k} \le 2^{-(2k-1)} + 2^{-(k-1/2)} \xrightarrow[k \to \infty]{} 0,
\end{equation*}
so $|\mathcal{E} \cap \{0,\dots,\nu'_k\}^2|/(\nu'_k + 1)^2 \to 0$; hence $\mathcal{E}^c$ does not have double natural density zero either. Since $|\mathcal{E} \cap \{0,\dots,\nu\}^2|/(\nu+1)^2$ is the $(C,1,1)$-mean of $z$ at $(\nu,\nu)$, these two estimates also show that $z$ is not $(C,1,1)$-summable.

For the classical double Abel method $P_1^2$ ($p_{mn}\equiv 1$, $q_m=m$, $r_n=n$), setting $a_k = b_k := 1 - \frac{1}{2S_k} \to 1^-$ yields
\begin{equation*}
    (1 - a_k) \sum_{m \in G} a_k^m \ge \frac{1}{2S_k} \sum_{m=S_k}^{2S_k - 1} a_k^m \ge \frac{1}{2}\left(1 - \frac{1}{2S_k}\right)^{2S_k} \xrightarrow[k \to \infty]{} \frac{1}{2e},
\end{equation*}
and therefore
\begin{equation}\label{eq:abel_limsup}
    \limsup_{a,b \to 1^-} (1-a)(1-b) \sum_{(m,n) \in \mathcal{E}} a^m b^n \ge \frac{1}{4e^2} > 0.
\end{equation}
Thus $\mathcal{E}$ does not have $P_1^2$-density zero; by Theorem~\ref{thm:doubling_equiv}, the same holds for every unit-weight method $P_{1,q',r'}^2$ with $R^* = 1$ satisfying the doubling condition \eqref{eq:doubling}. Moreover, because $\mathcal{E}^c$ does not have double natural density zero, Theorem~\ref{thm:doubling_equiv} applied with $q_m = m$ and $r_n = n$ implies that $\mathcal{E}^c$ does not have $P_1^2$-density zero either. Finally, along $a_k' = b_k' := 1 - T_k^{-1} \to 1^-$, the relation $G \cap [T_k, S_{k+1}) = \emptyset$ yields
\begin{equation*}
    (1-a_k') \sum_{m \in G} (a_k')^m \le \frac{|G \cap [0, T_k)|}{T_k} + (a_k')^{S_{k+1}} \le 2^{-(2k-1)} + 2^{-(k-1/2)} + \exp\Big(-\frac{S_{k+1}}{T_k}\Big) \xrightarrow[k \to \infty]{} 0,
\end{equation*}
since $S_{k+1}/T_k \ge 2^{k+1/2} - T_k^{-1}$. Hence $(1-a)(1-b)\sum_{(m,n) \in \mathcal{E}} a^m b^n$ tends to $0$ along $(a_k', a_k')$, whereas along $(a_k, a_k)$ its limit inferior is at least $1/(4e^2)$ by the estimate preceding \eqref{eq:abel_limsup}. Consequently, $z$ is not statistically convergent (to any limit) with respect to the double natural density or the double Abel method, and it is summable neither by $(C,1,1)$ nor by the double Abel method.

We now prove that $\delta_{P_{1,q,q}}^2(\mathcal{E}) = 0$. Writing $a = e^{-h}$ and $b = e^{-\tilde{h}}$ ($h, \tilde{h} > 0$), the normalized $P_{1,q,q}^2$-sum over $\mathcal{E} = G \times G$ factors as $f(e^{-h}) f(e^{-\tilde{h}})$, where
\begin{equation*}
    f(e^{-h}) := \frac{1}{F(e^{-h})} \sum_{m \in G} e^{-h q_m} = \frac{\sum_{k=2}^{\infty} G_k(h)}{\sum_{k=1}^{\infty} F_k(h)},
\end{equation*}
with $G_k(h) := \sum_{m=S_k}^{2S_k-1} e^{-h q_m}$ and $F_k(h) := \sum_{m=T_{k-1}}^{T_k-1} e^{-h q_m}$. It suffices to prove $\lim_{h \to 0^+} f(e^{-h}) = 0$. For each $k \ge 2$ and $h > 0$, consider two cases:
\begin{itemize}
    \item If $h \ell_k \le 1$, then $T_k^2 \le q_m \le T_k^2 + \ell_k$ for all $m \in B_k$ yields $G_k(h) \le S_k e^{-h T_k^2}$ and $F_k(h) \ge \ell_k e^{-h T_k^2 - 1}$, whence
    \begin{equation*}
        \frac{G_k(h)}{F_k(h)} \le \frac{e S_k}{\ell_k} \le \frac{8e}{7} 2^{-(k - 1/2)} =: \rho_k.
    \end{equation*}
    \item If $h \ell_k > 1$, then $\ell_k < T_k$ implies $h > T_k^{-1}$, so $h q_m \ge h T_k^2 > T_k$ for every $m \in B_k$, and thus $G_k(h) \le S_k e^{-T_k} < T_k e^{-T_k}$.
\end{itemize}
Note that $C^* := \sum_{k=2}^{\infty} T_k e^{-T_k} < \infty$ is independent of $h$, and $(\rho_k)_{k \ge 2}$ decreases to $0$. Fix any integer $k_0 \ge 2$ and set $\sigma_{k_0} := \sum_{k=2}^{k_0 - 1} S_k$. Splitting $\sum_{k=2}^{\infty} G_k(h)$ into $k < k_0$, $k \ge k_0$ with $h \ell_k \le 1$, and $k \ge k_0$ with $h \ell_k > 1$, we obtain for all $h > 0$:
\begin{equation*}
    0 \le f(e^{-h}) \le \frac{\sigma_{k_0} + C^*}{F(e^{-h})} + \rho_{k_0} \frac{\sum_{k \ge k_0} F_k(h)}{F(e^{-h})} \le \frac{\sigma_{k_0} + C^*}{F(e^{-h})} + \rho_{k_0}.
\end{equation*}
Since $F(e^{-h}) \to \infty$ as $h \to 0^+$, it follows that $0 \le \limsup_{h \to 0^+} f(e^{-h}) \le \rho_{k_0}$. Letting $k_0 \to \infty$ gives $\lim_{h \to 0^+} f(e^{-h}) = 0$, and therefore $\delta_{P_{1,q,q}}^2(\mathcal{E}) = 0$. Consequently, $st_{P_{1,q,q}}^2\text{-}\lim z_{mn} = 0$; moreover, $z$ is $P_{1,q,q}^2$-summable to $0$, since its normalized transform is the normalized sum over $\mathcal{E}$. Together with Theorem~\ref{thm:inclusion_weighted} and Corollary~\ref{cor:regular_exponents}, this shows that, under the same unit weights, $P_{1,q,q}^2$-statistical convergence strictly extends both M\'{o}ricz's double statistical convergence and classical double Abel ($P_1^2$) statistical convergence, and that the inclusion in Theorem~\ref{thm:inclusion_weighted}(i) is strict for $p_{mn} \equiv 1$.
\end{example}

The separation in Example~\ref{ex:strict_separation} is consistent with Theorem~\ref{thm:doubling_equiv} and Corollary~\ref{cor:regular_exponents}: the doubling condition \eqref{eq:doubling} fails for $\Pi(X,Y) = N_q(X) N_q(Y)$. Indeed, for $k \ge 2$ and $X_k := T_k^2 - 1$ we have $N_q(X_k) = T_{k-1}$, while $T_k^2 + \ell_k - 1 \le 2X_k < T_{k+1}^2$ gives $N_q(2X_k) = T_k$; hence $N_q(2X_k)/N_q(X_k) = 2^{2k-1} \to \infty$. Note also that the exponents \eqref{eq:block_exponents} are integers, so that, by Remark~\ref{rem:regularity_hypotheses}(iii), $P_{1,q,q}^2$ can be written as a classical double power series method with $0$--$1$ weights supported on the sparse set $\{(q_m - q_0,\, q_n - q_0) : m,n \in \mathbb{N}_0\}$, applied to a re-indexed copy of the sequence. The comparison above, however, concerns the same sequence on the same index set with the same weights $p_{mn} \equiv 1$; in this comparison, the separation is produced entirely by the gaps of the exponent sequence.

\section{Korovkin-Type Approximation Theorem}\label{sec:korovkin}

Let $D \subset \mathbb{R}^2$ be a compact and let $C(D)$ be the Banach space of all real-valued continuous functions on $D$, equipped with the supremum norm $\|f\|_{C(D)} := \sup_{(x,y) \in D} |f(x,y)|$. For a positive linear operator $L_{mn} : C(D) \to C(D)$, we write $L_{mn}(f; x,y) := (L_{mn} f)(x,y)$ and denote the four Korovkin test functions by $f_0(x,y) = 1$, $f_1(x,y) = x$, $f_2(x,y) = y$, and $f_3(x,y) = x^2 + y^2$.

The proof of the following Korovkin-type theorem is standard: it combines a uniform estimate with the stability of the zero-density ideal under subsets and finite unions. We include it in order to transfer the strict separation of Example~\ref{ex:strict_separation} to bivariate positive linear operators.

\begin{lemma}\label{lem:korovkin_estimate}
Let $(L_{mn})$ be a double sequence of positive linear operators from $C(D)$ into itself. For any $f \in C(D)$ and any $\varepsilon > 0$, there exists a constant $B > 0$ (depending only on $f$, $\varepsilon$, and $D$) such that
\begin{equation*}
    \|L_{mn}(f) - f\|_{C(D)} \le \varepsilon + B \sum_{i=0}^{3} \|L_{mn}(f_i) - f_i\|_{C(D)} \qquad \text{for all } m,n \in \mathbb{N}_0.
\end{equation*}
\end{lemma}

\begin{proof}
Set $M := \|f\|_{C(D)}$ and choose $C_1 > 0$ such that $|x| \le C_1$ and $|y| \le C_1$ for all $(x,y) \in D$. By uniform continuity of $f$ on $D$, there exists $\delta > 0$ such that $|f(u,v) - f(x,y)| < \varepsilon + \frac{2M}{\delta^2}\big((u-x)^2 + (v-y)^2\big)$ for all $(u,v), (x,y) \in D$. Applying linearity and positivity of $L_{mn}$ to $f(u,v) - f(x,y) f_0(u,v)$ and expanding $(u-x)^2 + (v-y)^2$ in terms of $f_0, f_1, f_2, f_3$ yields the stated bound with $B := \max\big\{\varepsilon + M + \frac{4MC_1^2}{\delta^2},\, \frac{4MC_1}{\delta^2},\, \frac{2M}{\delta^2}\big\}$.
\end{proof}

\begin{theorem}\label{thm:korovkin}
Let $(L_{mn})$ be a double sequence of positive linear operators from $C(D)$ into itself. The following statements are equivalent:

    (i) $st_{P_{p,q,r}}^2\text{-}\lim \|L_{mn}(f_i) - f_i\|_{C(D)} = 0$ for $i = 0, 1, 2, 3$.

    (ii) $st_{P_{p,q,r}}^2\text{-}\lim \|L_{mn}(f) - f\|_{C(D)} = 0$ for all $f \in C(D)$.
\end{theorem}

\begin{proof}
The implication (ii) $\Rightarrow$ (i) is immediate since $f_i \in C(D)$. Conversely, assume (i), fix $f \in C(D)$, and let $\varepsilon' > 0$. Applying Lemma~\ref{lem:korovkin_estimate} with $\varepsilon := \varepsilon'/2$ produces a constant $B > 0$ such that
\begin{equation*}
    \big\{(m,n) \in \mathbb{N}_0^2 : \|L_{mn}(f) - f\|_{C(D)} \ge \varepsilon'\big\}
    \subseteq \bigcup_{i=0}^{3} \left\{(m,n) \in \mathbb{N}_0^2 : \|L_{mn}(f_i) - f_i\|_{C(D)} \ge \frac{\varepsilon'}{8B}\right\}.
\end{equation*}
By (i), each set on the right-hand side has $P_{p,q,r}^2$-density zero. Since the zero-density ideal is stable under subsets and finite unions, $\delta_{P_{p,q,r}}^2(\{(m,n) \in \mathbb{N}_0^2 : \|L_{mn}(f) - f\|_{C(D)} \ge \varepsilon'\}) = 0$.
\end{proof}

We now apply Theorem~\ref{thm:korovkin} to positive linear operators constructed from the bivariate Kantorovich operators. Throughout, the weights are fixed as $p_{mn} \equiv 1$; in particular, the classical double Abel method and the method $P_{1,q,q}^2$ used below differ only in their exponents.

\begin{example}\label{ex:kantorovich}
Let $D = [0,1] \times [0,1]$, and consider the classical bivariate Kantorovich operators on $C(D)$, defined by
\begin{align*}
    K_{mn}(f; x,y) &= (m+1)(n+1) \sum_{k=0}^{m} \sum_{j=0}^{n} \binom{m}{k} x^k (1-x)^{m-k} \binom{n}{j} y^j (1-y)^{n-j} \\
    &\quad \times \int_{k/(m+1)}^{(k+1)/(m+1)} \int_{j/(n+1)}^{(j+1)/(n+1)} f(u,v)\,dv\,du.
\end{align*}
Let $p_{mn} \equiv 1$, let $(q_m)$ and $(r_n)$ be the exponent sequences \eqref{eq:block_exponents}, and let $\mathcal{E} = G \times G$ be the exceptional index set \eqref{eq:exceptional_set} from Example~\ref{ex:strict_separation}. Put $z_{mn} := \chi_{\mathcal{E}}(m,n)$ and define positive linear operators $L_{mn} : C(D) \to C(D)$ by
\begin{equation}\label{eq:modified_operator}
    L_{mn}(f; x,y) := (1 + z_{mn}) K_{mn}(f; x,y).
\end{equation}

Since $K_{mn}(f_0; x,y) = 1$, we have $\|L_{mn}(f_0) - f_0\|_{C(D)} = z_{mn}$. By Example~\ref{ex:strict_separation}, $(z_{mn})$ fails to converge to $0$ in Pringsheim's sense, in M\'{o}ricz's double statistical sense, in the classical double Abel ($P_1^2$) statistical sense, and in the $P_{1,q',r'}^2$-statistical sense for every unit-weight method with $R^* = 1$ satisfying the doubling condition \eqref{eq:doubling}; moreover, by \eqref{eq:abel_limsup}, $(z_{mn})$ is not $P_1^2$-summable to $0$. Hence the corresponding approximation property fails already for $f = f_0$ in each of these modes; in particular, neither the classical Korovkin-type theorem, nor its double statistical version \cite{Dirik2010}, nor the Korovkin-type theorem for double power series methods \cite{SahinOkcu2018} with $p_{mn} \equiv 1$ applies to $(L_{mn})$.

On the other hand, classical properties of the bivariate Kantorovich operators give $P\text{-}\lim_{m,n} \|K_{mn}(f_i) - f_i\|_{C(D)} = 0$ for $i = 0,1,2,3$ and $\|K_{mn}(f)\|_{C(D)} \le \|f\|_{C(D)}$ for all $f \in C(D)$. Hence, writing $M_i := \|f_i\|_{C(D)}$,
\begin{equation*}
    \|L_{mn}(f_i) - f_i\|_{C(D)} \le \|K_{mn}(f_i) - f_i\|_{C(D)} + M_i z_{mn} \qquad (i = 0,1,2,3).
\end{equation*}
Since $P_{1,q,q}^2$ is regular, Proposition~\ref{prop:inclusion} gives $st_{P_{1,q,q}}^2\text{-}\lim \|K_{mn}(f_i) - f_i\|_{C(D)} = 0$, and by Example~\ref{ex:strict_separation}, $st_{P_{1,q,q}}^2\text{-}\lim z_{mn} = 0$. Consequently, $st_{P_{1,q,q}}^2\text{-}\lim \|L_{mn}(f_i) - f_i\|_{C(D)} = 0$ for $i = 0,1,2,3$, and Theorem~\ref{thm:korovkin} yields
\begin{equation*}
    st_{P_{1,q,q}}^2\text{-}\lim \|L_{mn}(f) - f\|_{C(D)} = 0 \qquad \text{for all } f \in C(D).
\end{equation*}
\end{example}

\section{Rates of $P_{p,q,r}^2$-Statistical Convergence}\label{sec:rates}

Throughout this section, let $D \subset \mathbb{R}^2$ be compact and convex (for example, a closed rectangle). For $f \in C(D)$ and $\delta \ge 0$, the classical modulus of continuity is defined by
\begin{equation*}
    \omega(f, \delta) := \sup \left\{|f(u,v) - f(x,y)| : (u,v), (x,y) \in D,\; \sqrt{(u-x)^2 + (v-y)^2} \le \delta\right\},
\end{equation*}
so that $\omega(f, 0) = 0$. Since $D$ is convex, $\omega(f, \cdot)$ has the well-known property $\omega(f, \lambda\delta) \le (1 + \lfloor \lambda \rfloor)\,\omega(f, \delta)$ for all $\lambda, \delta > 0$. Applying it with $\lambda = \sqrt{(u-x)^2 + (v-y)^2}/\delta$ and using $\lfloor \lambda \rfloor \le \lambda^2$ for $\lambda \ge 0$, we obtain
\begin{equation}\label{eq:modulus_prop}
    |f(u,v) - f(x,y)| \le \omega(f, \delta)\left(1 + \frac{(u-x)^2 + (v-y)^2}{\delta^2}\right) \qquad (\delta > 0)
\end{equation}
for all $(u,v), (x,y) \in D$. Note that compactness of $D$ alone does not suffice here: on a disconnected compact set such as $D = \{(0,0), (1,0)\}$ with $f(0,0) = 0$ and $f(1,0) = 1$, one has $\omega(f, \delta) = 0$ for all $0 < \delta < 1$, so \eqref{eq:modulus_prop} fails, and so may the estimates derived from it.

\begin{definition}\label{def:rates}
Let $c = (c_{mn})$ be a positive double sequence that is non-increasing in each index, that is, $c_{m+1,n} \le c_{mn}$ and $c_{m,n+1} \le c_{mn}$ for all $m,n \in \mathbb{N}_0$, and let $x = (x_{mn})$ be a real double sequence.

    (i) We write $x_{mn} - L = st_{P_{p,q,r}}^2\text{-}o(c_{mn})$ (meaning that $(x_{mn} - L)/c_{mn}$ is $P_{p,q,r}^2$-statistically convergent to $0$) if for every $\varepsilon > 0$,
    \begin{equation*}
        \delta_{P_{p,q,r}}^2\big(\{(m,n) \in \mathbb{N}_0^2 : |x_{mn} - L| \ge \varepsilon c_{mn}\}\big) = 0.
    \end{equation*}

    (ii) We write $x_{mn} = st_{P_{p,q,r}}^2\text{-}O(c_{mn})$ if there exists $M > 0$ such that
    \begin{equation*}
        \delta_{P_{p,q,r}}^2\big(\{(m,n) \in \mathbb{N}_0^2 : |x_{mn}| \ge M c_{mn}\}\big) = 0.
    \end{equation*}
\end{definition}

Since $0 < c_{mn} \le c_{00}$ for all $m,n$, the relation $x_{mn} - L = st_{P_{p,q,r}}^2\text{-}o(c_{mn})$ implies $st_{P_{p,q,r}}^2\text{-}\lim x_{mn} = L$; if, in addition, $P\text{-}\lim_{m,n} c_{mn} = 0$, it describes the rate of this convergence.

The elementary algebraic rules for these rates follow directly from monotonicity and finite subadditivity of $\delta_{P_{p,q,r}}^2$ (cf.\ \cite{DirikBelen2026, Soylemez2021}):

\begin{lemma}\label{lem:rate_algebra}
Let $a = (a_{mn})$ and $b = (b_{mn})$ be positive double sequences that are non-increasing in each index, and put $c_{mn} := \max\{a_{mn}, b_{mn}\}$. If $x_{mn} - L_1 = st_{P_{p,q,r}}^2\text{-}o(a_{mn})$ and $y_{mn} - L_2 = st_{P_{p,q,r}}^2\text{-}o(b_{mn})$, then for any $\lambda \in \mathbb{R}$,
\begin{equation*}
    (x_{mn} - L_1) \pm (y_{mn} - L_2) = st_{P_{p,q,r}}^2\text{-}o(c_{mn}) \quad \text{and} \quad \lambda(x_{mn} - L_1) = st_{P_{p,q,r}}^2\text{-}o(a_{mn}).
\end{equation*}
The corresponding statements hold when $o(\cdot)$ is replaced by $O(\cdot)$ throughout.
\end{lemma}

For each $(x,y) \in D$, define $\phi_{x,y}(u,v) := (u-x)^2 + (v-y)^2$, and for a positive linear operator $L_{mn} : C(D) \to C(D)$, set
\begin{equation*}
    \alpha_{mn} := \left(\sup_{(x,y) \in D} L_{mn}(\phi_{x,y}; x,y)\right)^{1/2}.
\end{equation*}

\begin{lemma}\label{lem:deterministic_bound}
Let $D \subset \mathbb{R}^2$ be compact and convex, and let $(L_{mn})$ be a double sequence of positive linear operators from $C(D)$ into itself. Then for every $f \in C(D)$ and all $m,n \in \mathbb{N}_0$,
\begin{equation*}
    \|L_{mn}(f) - f\|_{C(D)} \le \|f\|_{C(D)} \|L_{mn}(f_0) - f_0\|_{C(D)} + \omega(f, \alpha_{mn})\big(\|L_{mn}(f_0) - f_0\|_{C(D)} + 2\big).
\end{equation*}
\end{lemma}

\begin{proof}
Fix $f \in C(D)$, $(x,y) \in D$, and $\delta > 0$. By positivity and linearity of $L_{mn}$ together with \eqref{eq:modulus_prop},
\begin{align*}
    |L_{mn}(f; x,y) - f(x,y)|
    &\le L_{mn}\big(|f(u,v) - f(x,y)|; x,y\big) + \|f\|_{C(D)} |L_{mn}(f_0; x,y) - f_0(x,y)| \\
    &\le \omega(f, \delta)\left(|L_{mn}(f_0; x,y) - f_0(x,y)| + 1 + \frac{1}{\delta^2} L_{mn}(\phi_{x,y}; x,y)\right) \\
    &\quad + \|f\|_{C(D)} |L_{mn}(f_0; x,y) - f_0(x,y)|.
\end{align*}
Taking the supremum over $(x,y) \in D$ gives
\begin{equation}\label{eq:sup_bound}
    \|L_{mn}(f) - f\|_{C(D)} \le \|f\|_{C(D)} \|L_{mn}(f_0) - f_0\|_{C(D)} + \omega(f, \delta)\left(\|L_{mn}(f_0) - f_0\|_{C(D)} + 1 + \frac{\alpha_{mn}^2}{\delta^2}\right).
\end{equation}
If $\alpha_{mn} > 0$, choosing $\delta = \alpha_{mn}$ in \eqref{eq:sup_bound} yields the claim. If $\alpha_{mn} = 0$, the term $\alpha_{mn}^2/\delta^2$ vanishes identically for every $\delta > 0$, and letting $\delta \to 0^+$ (using $\omega(f, \delta) \to 0$) yields the same inequality.
\end{proof}

We now give a rate estimate for $P_{p,q,r}^2$-statistical convergence, which will be applied to the operators of Example~\ref{ex:kantorovich} in Remark~\ref{rem:kantorovich_rate}.

\begin{theorem}\label{thm:rates_korovkin}
Let $D \subset \mathbb{R}^2$ be compact and convex, let $(L_{mn})$ be a double sequence of positive linear operators from $C(D)$ into itself, let $f \in C(D)$, and let $a = (a_{mn})$ and $b = (b_{mn})$ be positive double sequences that are non-increasing in each index. Suppose that

    (i) $\|L_{mn}(f_0) - f_0\|_{C(D)} = st_{P_{p,q,r}}^2\text{-}o(a_{mn})$, and

    (ii) $\omega(f, \alpha_{mn}) = st_{P_{p,q,r}}^2\text{-}o(b_{mn})$.

Then
\begin{equation*}
    \|L_{mn}(f) - f\|_{C(D)} = st_{P_{p,q,r}}^2\text{-}o(c_{mn}),
\end{equation*}
where $c_{mn} := \max\{a_{mn}, b_{mn}\}$. The corresponding conclusion holds when $o(\cdot)$ is replaced by $O(\cdot)$ throughout.
\end{theorem}

\begin{proof}
Using $\omega(f, \alpha_{mn}) \le 2\|f\|_{C(D)}$ in Lemma~\ref{lem:deterministic_bound}, we obtain
\begin{equation*}
    \|L_{mn}(f) - f\|_{C(D)} \le 3\|f\|_{C(D)} \|L_{mn}(f_0) - f_0\|_{C(D)} + 2\omega(f, \alpha_{mn}).
\end{equation*}
The desired $o(c_{mn})$ (respectively, $O(c_{mn})$) rate now follows directly from hypotheses (i)--(ii), Lemma~\ref{lem:rate_algebra}, and the monotonicity of $\delta_{P_{p,q,r}}^2$.
\end{proof}

Recall that $f \in C(D)$ belongs to the Lipschitz class $\mathrm{Lip}_M(\beta)$ ($M > 0$, $0 < \beta \le 1$) if $|f(u,v) - f(x,y)| \le M\big((u-x)^2 + (v-y)^2\big)^{\beta/2}$ for all $(u,v), (x,y) \in D$.

\begin{corollary}\label{cor:lipschitz_rate}
Let $D \subset \mathbb{R}^2$ be compact and convex, let $(L_{mn})$ be a double sequence of positive linear operators from $C(D)$ into itself, and suppose there exists a positive double sequence $a = (a_{mn})$, non-increasing in each index, such that
\begin{equation*}
    \|L_{mn}(f_i) - f_i\|_{C(D)} = st_{P_{p,q,r}}^2\text{-}o(a_{mn}) \qquad (i = 0,1,2,3).
\end{equation*}
Then, for every $f \in \mathrm{Lip}_M(\beta)$ ($M > 0$, $0 < \beta \le 1$),
\begin{equation*}
    \|L_{mn}(f) - f\|_{C(D)} = st_{P_{p,q,r}}^2\text{-}o(c_{mn}), \qquad c_{mn} := \max\{a_{mn}, a_{mn}^{\beta/2}\}.
\end{equation*}
The same statement holds for $O(\cdot)$ rates.
\end{corollary}

\begin{proof}
Since $L_{mn}(\phi_{x,y}; x,y)$ is a linear combination of $L_{mn}(f_i; x,y) - f_i(x,y)$ ($i = 0,1,2,3$) with bounded coefficients on $D$, Lemma~\ref{lem:rate_algebra} yields $\alpha_{mn}^2 = st_{P_{p,q,r}}^2\text{-}o(a_{mn})$. For every $\varepsilon > 0$, the identity $\{\alpha_{mn} \ge \varepsilon \sqrt{a_{mn}}\} = \{\alpha_{mn}^2 \ge \varepsilon^2 a_{mn}\}$ gives $\alpha_{mn} = st_{P_{p,q,r}}^2\text{-}o(\sqrt{a_{mn}})$. Because $f \in \mathrm{Lip}_M(\beta)$ implies $\omega(f, \alpha_{mn}) \le M \alpha_{mn}^\beta$, it follows that $\omega(f, \alpha_{mn}) = st_{P_{p,q,r}}^2\text{-}o(a_{mn}^{\beta/2})$. Applying Theorem~\ref{thm:rates_korovkin} with $b_{mn} := a_{mn}^{\beta/2}$ completes the proof (the $O(\cdot)$ case is analogous).
\end{proof}

\begin{remark}\label{rem:kantorovich_rate}
For the operators $(L_{mn})$ of Example~\ref{ex:kantorovich} on $D = [0,1]^2$, a direct computation gives
\begin{equation*}
    K_{mn}((u-x)^2; x,y) = \frac{(m-1)x(1-x) + 1/3}{(m+1)^2} \le \frac{1}{3(m+1)}
\end{equation*}
for all $m \in \mathbb{N}_0$ and $x \in [0,1]$, and symmetrically for $(v-y)^2$. Put $b_{mn} := \big(\frac{1}{m+1} + \frac{1}{n+1}\big)^{\beta/2}$; this double sequence is non-increasing in each index and $P\text{-}\lim_{m,n} b_{mn} = 0$. Then, for all $(m,n) \notin \mathcal{E}$, we have $\|L_{mn}(f_0) - f_0\|_{C(D)} = 0$ and $\alpha_{mn} \le \big(\frac{1}{3(m+1)} + \frac{1}{3(n+1)}\big)^{1/2}$; hence $\omega(f, \alpha_{mn}) \le M \alpha_{mn}^{\beta} \le 3^{-\beta/2} M\, b_{mn}$ for every $f \in \mathrm{Lip}_M(\beta)$. Since $\delta_{P_{1,q,q}}^2(\mathcal{E}) = 0$, hypotheses (i) and (ii) of Theorem~\ref{thm:rates_korovkin} hold in their $O(\cdot)$ form with $a_{mn} = b_{mn}$, and therefore, for every $f \in \mathrm{Lip}_M(\beta)$,
\begin{equation*}
    \|L_{mn}(f) - f\|_{C(D)} = st_{P_{1,q,q}}^2\text{-}O\left(\left(\frac{1}{m+1} + \frac{1}{n+1}\right)^{\beta/2}\right).
\end{equation*}
\end{remark}

\section{Concluding Remarks}

We have studied a power series method $P_{p,q,r}^2$ for double sequences with strictly increasing sequences $(q_m)$ and $(r_n)$ of nonnegative real exponents. We characterized its regularity on bounded Pringsheim-convergent double sequences for every $R^* \in (0,\infty]$ and showed that, for $R^* = \infty$, the factors $a^{q_\mu}$ and $b^{r_\upsilon}$ in the regularity conditions cannot be omitted (Theorem~\ref{thm:regularity} and Remark~\ref{rem:regularity_hypotheses}). Over all weight sequences, regular methods $P_{p,q,r}^2$ produce no statistically convergent double sequences beyond those obtained by regular classical double power series methods (Proposition~\ref{prop:union_equivalence}). For a fixed weight sequence and $R^* = 1$, we proved that bounded perturbations and positive multiples of the exponents preserve densities and the summability of bounded double sequences (Lemma~\ref{lem:perturbation}); that $P_{p,q,r}^2$ includes the weighted mean method $(\bar{N},p)$ for bounded double sequences without any regularity assumption (Theorem~\ref{thm:inclusion_weighted}); and that the zero-density ideals of $P_{p,q,r}^2$ and $(\bar{N},p)$ coincide under the doubling condition \eqref{eq:doubling} on the counting function $\Pi$ (Theorem~\ref{thm:doubling_equiv}). If this condition fails, $P_{p,q,r}^2$-statistical convergence can be strictly stronger than statistical convergence with respect to the double natural density and the double Abel method, with $p_{mn} \equiv 1$ in all three methods; the same example shows that the inclusion in Theorem~\ref{thm:inclusion_weighted}(i) can be strict (Example~\ref{ex:strict_separation}). We also proved a Vitali-type characterization of strong convergence and a Korovkin-type theorem. The latter applies to positive linear operators constructed from the bivariate Kantorovich operators, to which the classical, double statistical, and double Abel versions of the Korovkin theorem do not apply (Example~\ref{ex:kantorovich}). Finally, for compact convex subsets $D$ of $\mathbb{R}^2$, we gave rate estimates in terms of the modulus of continuity.

We mention some questions left open by this work. First, the comparison results of Section~\ref{sec:comparison} assume $R^* = 1$; for a fixed weight sequence, the remaining values $R^* \in (0,1) \cup (1,\infty]$, including the case $R^* = \infty$ of Borel-type methods, are not covered and require separate investigation. Second, we do not know whether the doubling condition \eqref{eq:doubling} can be replaced by a condition that is both necessary and sufficient for the equality of the zero-density ideals of $P_{p,q,r}^2$ and $(\bar{N},p)$. Third, the inclusion relations between two methods $P_{p,q,r}^2$ and $P_{p,q',r'}^2$ with the same weights remain to be characterized; Lemma~\ref{lem:perturbation} gives only a sufficient condition for them to coincide.

\section*{Declarations}

\noindent\textbf{Funding:} The author declares that no funds, grants, or other support were received during the preparation of this manuscript.

\noindent\textbf{Competing interests:} The author has no relevant financial or non-financial interests to disclose.

\noindent\textbf{Data availability:} Data sharing is not applicable to this article as no datasets were generated or analyzed during the current study.

\end{document}